%% file: main.tex
\documentclass[a4paper,preprint,12pt]{elsarticle}
\usepackage{amsmath,amssymb,bm,amsthm,booktabs,graphicx,array,tabularx}
\usepackage[margin=25mm]{geometry}
\usepackage{microtype}
\usepackage{placeins}
\usepackage[colorlinks=true,linkcolor=blue,citecolor=blue,urlcolor=blue]{hyperref}
\usepackage{booktabs}
\usepackage{multirow}
\usepackage{siunitx}
\newtheorem{proposition}{Proposition}

\makeatletter
\def\ps@pprintTitle{\let\@oddhead\@empty\let\@evenhead\@empty
  \def\@oddfoot{\hfil\thepage\hfil}\let\@evenfoot\@oddfoot}
\makeatother
\graphicspath{{figures/}}
\journal{Aerospace Science and Technology}

\input{data/results_macros}
\input{data/review_macros}
\input{data/solver_macros}
\begin{document}
\begin{frontmatter}
\title{Semi-analytical powered-landing guidance with two-level thrust switching and attitude smoothness}
\author[yushi]{Wen-Bo Li}
\author[beihang]{Dai Shen}
\author[yushi]{Ji-Chao Tian}
\author[yushi]{Jin-Kun Zheng}
\author[beihang,lab]{Sheng-Ping Gong\corref{cor}}
\cortext[cor]{Corresponding author.}
\ead{gongsp@buaa.edu.cn}
\affiliation[yushi]{organization={Beijing Yushi Space Aerospace Technology Co., Ltd.},city={Beijing},country={China}}
\affiliation[beihang]{organization={School of Astronautics, Beihang University},city={Beijing},postcode={102206},country={China}}
\affiliation[lab]{organization={State Key Laboratory of High-Efficiency Reusable Aerospace Transportation Technology},city={Beijing},postcode={102206},country={China}}
\begin{abstract}
Traditional numerical guidance methods for powered landing of reusable
launch vehicles are typically limited by high computational complexity
and inadequate real-time performance. Moreover, insufficient
consideration of attitude smoothness may lead to severe fluctuations
in guidance commands, while most existing methods focus on
single-thrust scenarios without explicitly addressing multi-engine
thrust switching.
To overcome these limitations, this paper proposes a semi-analytical
powered-landing guidance method incorporating attitude smoothness
and two-level thrust switching.
By exploiting the terminal velocity and position integrals and
deriving the optimal piecewise cubic attitude structure for an
auxiliary optimal control problem, the trajectory prediction is
reduced to a scalar quartic equation and a low-dimensional
quadratic optimization.
A piecewise cubic approximation of the aerodynamic residual is used
to incorporate aerodynamic effects while preserving analytical
integrability.
Furthermore, a three-phase guidance framework is established to
adaptively determine the ignition time, thrust-switching time,
and low-thrust magnitude through a unified coupled iteration.
Simulation results demonstrate favorable fuel economy, attitude
smoothness, and convergence properties, with a 99.994\% reduction
in computation time compared with successive convex programming
on an embedded platform.
\end{abstract}
\end{frontmatter}
\input{sections/introduction}
\input{sections/model}

\input{sections/predictor}
\input{sections/guidance}
\input{sections/results}
\FloatBarrier
\input{sections/conclusion}
\appendix
\input{sections/appendix}
\bibliographystyle{elsarticle-num}
\bibliography{references}
\end{document}

%% file: sections/introduction.tex
\section{Introduction}

Reusable launch vehicles (RLVs) represent one of the key technologies for achieving low-cost
and high-frequency access to space, with one of their core procedures being the realization of
high-precision and high-reliability powered landing during the return phase. The design of
powered landing guidance laws is a typical multi-objective and strongly constrained trajectory
optimization problem~\cite{malyuta2021}. It must not only satisfy the stringent constraints on
terminal position, velocity, and attitude but also balance multiple requirements including the
stability of the control system, the thrust adjustment capability of engines, and the
real-time performance of computations.

Early methods such as gravity-turn guidance~\cite{culler1957,cheng1966} and explicit
polynomial guidance~\cite{lu2019,wei2019} exhibit strong engineering practicability; however,
they face significant limitations in incorporating aerodynamic forces and process constraints,
and the algorithms themselves lack optimality---restricting their application in recoverable
rockets. Over the past two decades, research focus has gradually shifted toward numerical
solution methods for optimal control, which are primarily categorized into indirect methods
and direct methods. Indirect methods apply the Pontryagin's Maximum Principle to transform the
original problem into a two-point boundary value problem
(TPBVP)~\cite{lu2019,najson2005,topcu2005,rea2010,lu2018}. While these methods guarantee the
optimality of solutions, they are highly sensitive to the initial values of costate variables
and have difficulty dealing with path constraints, thus limiting their practical utility.
Among direct methods, convex optimization techniques have garnered considerable attention due
to their deterministic advantage of convergence in polynomial time~\cite{malyutaTutorial}. The
``lossless convexification'' technique proposed by Acikmese and Ploen~\cite{acikmese2007}
successfully addresses the lower thrust bound constraint and provides a globally optimal
solution for the fuel-optimal landing problem. Since then, this technique has been extended to
handle complex scenarios such as thrust pointing
constraints~\cite{blackmore2010,carson2011,acikmese2013}, affine and quadratic state
constraints~\cite{harris2013linear,harris2013quadratic,harris2014}, and nonlinear
mixed-integer dynamic models~\cite{blackmore2012,malyuta2020}. Sequential convex optimization
methods, including SCvx~\cite{mao2016,mao2017} and GuSTO~\cite{bonalli2019}, further solve
strongly nonlinear and nonconvex problems (e.g., aerodynamic forces~\cite{szmuk2016} and
six-degree-of-freedom (6-DOF) models~\cite{szmuk2020}) by iteratively solving local convex
approximations. In addition, numerous scholars have investigated convex optimization methods
that incorporate stochastic terms into dynamic models~\cite{liGong2025}, and the introduction
of chance constraints has significantly expanded the engineering application scope of such
algorithms~\cite{ono2015,yazar2020,chai2021}.

Traditional powered landing guidance methods largely rely on numerical optimization techniques
such as sequential convex optimization and pseudospectral methods. Although these methods can
handle complex dynamic models and constraints, they suffer from high computational burden,
convergence dependence on initial guesses, and difficulty in ensuring real-time
performance---limiting their direct implementation on on-board computers. Moreover, existing
methods often prioritize fuel optimality while neglecting the smoothness of attitude angle
variations, which may lead to severe fluctuations in attitude and thrust during actual flight
and reduce system reliability.

Meanwhile, most existing research focuses on the guidance problem under the single-thrust
mode, whereas engineering practice has demonstrated that the two-level thrust switching
strategy offers greater application value. The two-level thrust switching strategy refers to
a configuration in the powered landing process where multiple engines are ignited
simultaneously for rapid deceleration at the initial stage; subsequently, according to preset
switching conditions, some engines are shut down, and the system switches to a lower thrust
level for precise maneuvering, thereby achieving a smooth landing. Currently, this strategy is
adopted by vehicles such as the first stage of Starship and New Glenn. Compared with the
single-thrust mode, two-level thrust switching presents two main advantages:

\begin{enumerate}
\item[(1)]
It can balance the relationship between fuel consumption and landing thrust-to-weight ratio:
rapid deceleration at the initial stage helps reduce gravity losses and ensure fuel economy,
while smooth landing at the terminal stage improves terminal accuracy and increases the
feasible region~\cite{songWang2021}.

\item[(2)]
It shows stronger adaptability to aerodynamic parameter uncertainties: these uncertainties
are typically significant and greatly affect guidance, especially during the initial phase of
powered landing. In complex aerodynamic environments, the single-thrust mode relies on
engines' deep thrust modulation capability to achieve precise landing. By contrast,
two-level thrust switching partially compensates for aerodynamic disturbances through
adaptive adjustment of thrust switching time, thus reducing requirements for engine thrust
modulation.
\end{enumerate}

To overcome the challenges of current research and fully leverage the advantages of
two-level thrust switching, this paper proposes a semi-analytical powered-landing guidance
method that incorporates attitude smoothness. Through mathematical derivation, this method
constructs a closed-loop semi-analytical guidance framework, transforming the coupled
trajectory-prediction and parameter-update problem into a sequence of analytical calculations
and low-dimensional parameter optimizations. The main contributions of this paper can be
summarized as follows:

\begin{enumerate}
\item[(1)]
A piecewise cubic Hermite approximation of the aerodynamic residual is developed.
The residual and its first derivative are matched at each arc's endpoints, using
one-sided derivatives at the thrust switch. The aerodynamic residual integrals
can then be evaluated analytically. This approach incorporates aerodynamic effects into the trajectory
prediction while retaining its semi-analytical structure.

\item[(2)]
A semi-analytical trajectory-prediction formulation is developed by exploiting the terminal
velocity and position integrals. The terminal-velocity constraint is reduced to a scalar
quartic equation in the low-thrust duration, while the principal thrust direction is
determined analytically. An auxiliary fixed-time affine optimal control problem is further
introduced to derive a piecewise cubic attitude-profile structure. By incorporating the
terminal and switching constraints, the remaining attitude coefficients are determined
through a strictly convex quadratic minimization.

\item[(3)]
A three-phase, phase-dependent guidance law is developed, consisting of the pre-ignition,
high-thrust, and low-thrust phases. The predicted terminal altitude serves as a common scalar
residual for determining the ignition time, adjusting the high-to-low thrust duration ratio, and
updating the low-thrust magnitude. These phase-dependent parameter updates are integrated
with the trajectory-prediction calculations into a unified iterative procedure
for closed-loop guidance.

\end{enumerate}

In conclusion, the proposed algorithm features a clear process and low parameter dependence,
demonstrating excellent interpretability and portability. It is suitable for practical
engineering systems with strict requirements on computational resources and real-time
performance.

%% file: sections/model.tex
\section{Landing dynamics and guidance problem}

Section~2.1 presents the translational dynamics and the two-level
thrust schedule. Section~2.2 formulates the original landing
guidance problem and derives an approximate trajectory
prediction problem.
\subsection{Landing dynamics and two-level thrust schedule}
The landing frame is centered at the target, with $y$ upward and $x,z$ horizontal. The state consists of position $\bm r=(r_x,r_y,r_z)^\mathsf T$, velocity $\bm v=(v_x,v_y,v_z)^\mathsf T$, and mass $m$. Pitch $\theta$ rotates the thrust axis in the $x$--$y$ plane and yaw $\psi$ introduces its out-of-plane component. Vertical terminal thrust corresponds to $(\theta_{\mathrm f},\psi_{\mathrm f})=(\pi/2,0)$, where the subscript $\mathrm f$ denotes terminal values. The translational equations are
\begin{subequations}\label{eq:flightmodel}
\begin{align}
 \dot{\bm r}&=\bm v,
 &\dot m&=-\frac{F}{I_{\mathrm{sp}}g_0},
 \label{eq:mass}\\
 \dot{\bm v}&=\bm a_{\mathrm T}+\bm a_{\mathrm R}+\bm g,
 &\bm g&=(0,-g,0)^\mathsf T,
 \label{eq:dynamics}\\
 \bm a_{\mathrm T}&=\frac{F}{m}\bm d,
 &\bm a_{\mathrm R}&=-\frac{\rho S\|\bm v\|}{2m}
 \bm L^\mathsf T\bm C\bm L\bm v,
 \label{eq:thrustacceleration}\\
 \bm d&=(\cos\theta\cos\psi,\sin\theta\cos\psi,
 -\sin\psi)^\mathsf T,
 &\bm C&=\operatorname{diag}(C_x,C_y,C_z).
 \label{eq:aero}
\end{align}
\end{subequations}
where $\bm L$ is the rotation matrix from the landing frame
to the body frame, given by
\begin{equation}
 \bm L=
 \begin{bmatrix}
  \cos\psi&0&-\sin\psi\\
  0&1&0\\
  \sin\psi&0&\cos\psi
 \end{bmatrix}
 \begin{bmatrix}
  \cos\theta&\sin\theta&0\\
  -\sin\theta&\cos\theta&0\\
  0&0&1
 \end{bmatrix}.
 \label{eq:rotation}
\end{equation}
Here, $\bm a_{\mathrm T}$, $\bm a_{\mathrm R}$, and $\bm g$ denote the thrust,
aerodynamic, and gravitational accelerations, respectively.
$F$ is the total thrust, $\bm d$ is the unit thrust direction,
$I_{\mathrm{sp}}$ is the specific impulse, and $g_0$ is the
standard gravitational acceleration. The local gravity magnitude $g$
is set to $g_0$ in the present model.
$\rho$ and $S$ denote the atmospheric density and aerodynamic
reference area, respectively, and $C_x$, $C_y$, and $C_z$
are the aerodynamic coefficients along the body axes.
Gravity, atmospheric density, and aerodynamic coefficients
are assumed constant.

\begin{figure}[t]
    \centering
    \includegraphics[width=0.4\linewidth]{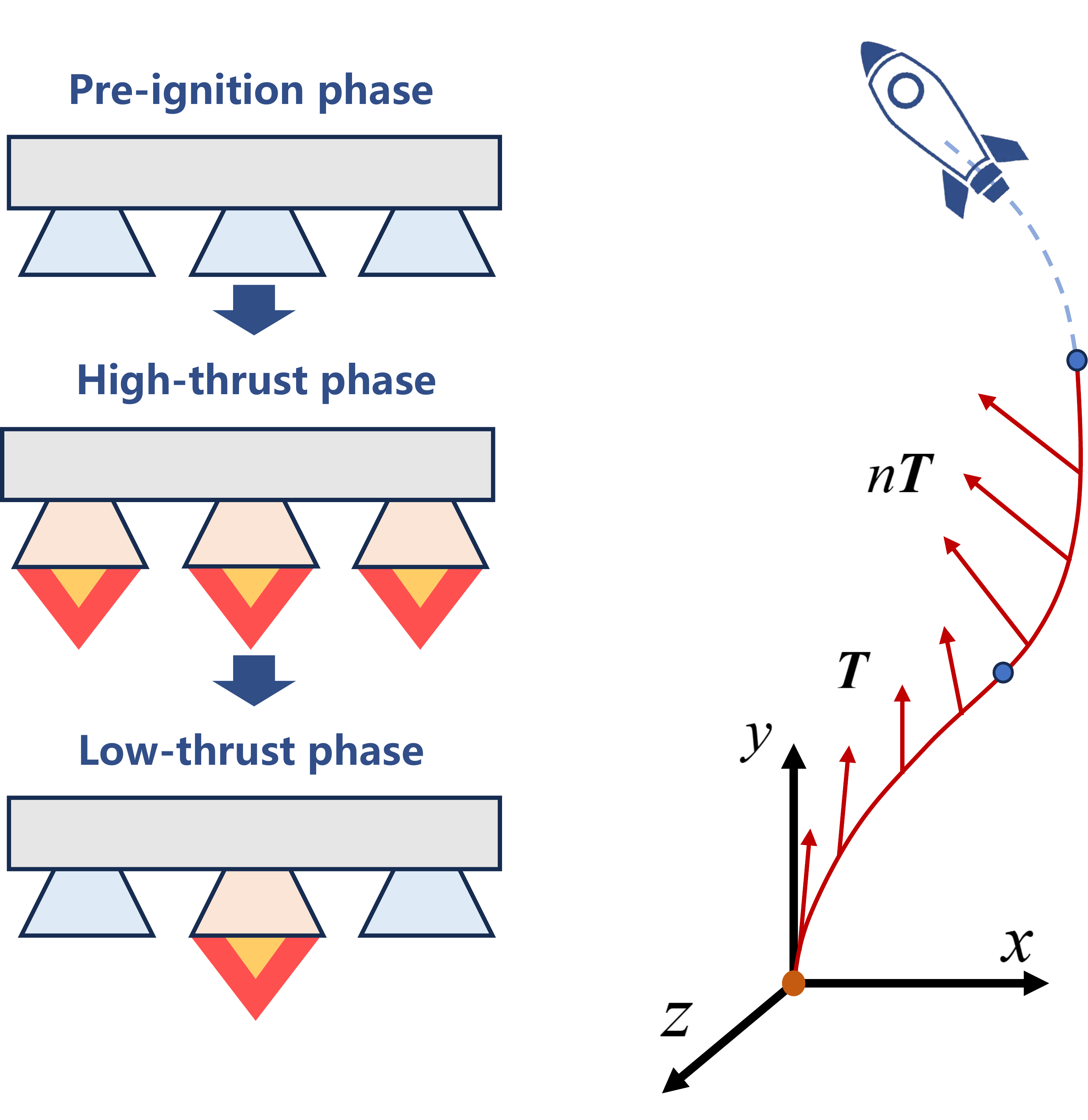}
    \caption{Three-phase powered-descent scenario.}
    \label{fig:landing_scenario}
\end{figure}

The landing maneuver considered in this study consists of
an unpowered pre-ignition phase followed by two powered
phases, as illustrated in Fig.~\ref{fig:landing_scenario}.
During the pre-ignition phase, the propulsion system is
inactive and the vehicle continues its descent. Following
ignition, the vehicle enters the high-thrust phase, in which
the engine cluster provides a total thrust of $nT$ for rapid
deceleration and trajectory correction. After engine-group
shutdown, the vehicle switches to the low-thrust phase,
with a total thrust of $T$, to complete the terminal descent.

Let $\tau$ denote the elapsed time from the initial state, $\ell$ the
low-thrust duration, and $\mu$ the ratio of the high-thrust duration
to the low-thrust duration. The switching and terminal times are
$\mu\ell$ and $t_{\mathrm f}$, respectively. The thrust schedule and mass history
are given by
\begin{subequations}\label{eq:schedule}
\begin{gather}
 t_{\mathrm f}=(1+\mu)\ell,
 \label{eq:times}\\
 F(\tau)=
 \begin{cases}
  nT,&0\leq\tau<\mu\ell,\\
  T,&\mu\ell\leq\tau\leq t_{\mathrm f},
 \end{cases}
 \label{eq:thrustschedule}\\
 m(\tau)=m_0-\frac{T}{I_{\mathrm{sp}}g_0}
 \begin{cases}
  n\tau,&0\leq\tau<\mu\ell,\\
  (n-1)\mu\ell+\tau,&\mu\ell\leq\tau\leq t_{\mathrm f}.
 \end{cases}
 \label{eq:masshistory}
\end{gather}
\end{subequations}
Here, $T$ is the low-thrust level, $n>1$ is the ratio of the high-
to low-thrust levels, and $m_0=m(0)$ is the initial mass.

\subsection{Guidance problem formulation and approximation}

Given the initial state $(\bm r_0,\bm v_0,m_0)$,
the landing maneuver aims to bring the vehicle to the target
with zero velocity and a vertically upward thrust direction,
while minimizing the squared attitude rates integrated over
the powered flight. The landing guidance problem is formulated as
\begin{equation}
 \begin{aligned}
  (\mathcal P_1)\qquad
  \min_{\ell,\mu,T,\theta(\cdot),\psi(\cdot)}
  \quad &J=\frac12\int_0^{t_{\mathrm f}}
  \left(\dot\theta^2+\dot\psi^2\right)\,\mathrm d\tau\\
  \text{s.t.}\quad
  &\text{Eqs.~\eqref{eq:flightmodel} and \eqref{eq:schedule}},\\
  &\bm r(0)=\bm r_0,\quad
  \bm v(0)=\bm v_0,\quad m(0)=m_0,\\
  &\bm r(t_{\mathrm f})=\bm 0,\quad \bm v(t_{\mathrm f})=\bm 0,\quad \theta(t_{\mathrm f})=\frac{\pi}{2},\quad \psi(t_{\mathrm f})=0,\\
  &\ell>0,\quad \mu\geq0,\quad T>0,\quad m(t_{\mathrm f})>0.
 \end{aligned}
 \label{eq:problem1}
\end{equation}
The initial attitude is left free in the pre-ignition
profile design.

Rather than solving $\mathcal P_1$ directly, the proposed
method decomposes it into trajectory prediction and
terminal-altitude correction. The trajectory prediction
problem is constructed by fixing $T$ and $\mu$, relaxing
$r_y(t_{\mathrm f})=0$, and approximating the nonlinear thrust
and aerodynamic accelerations.

Each attitude angle is decomposed into a constant reference
angle and a time-varying increment:
\begin{equation}
 \theta=\bar\theta+q_\theta,\qquad
 \psi=\bar\psi+q_\psi.
 \label{eq:angles}
\end{equation}
The reference angles describe the principal braking direction,
while the time-varying increments allow the thrust direction
to vary so as to satisfy the horizontal position and terminal
attitude constraints.

The thrust direction is expanded to second order in the pitch
increment $q_\theta$ and to first order in the total yaw angle
$\psi$ about zero. The reciprocal mass is expanded to first
order about $m_0$. To separate the thrust-acceleration magnitude
from the attitude-dependent terms, approximate $F/m$ by $(T/m_0)w(\tau)$, where the dimensionless
weight $w$ accounts for
both thrust switching and mass loss:
\begin{subequations}\label{eq:thrustmodel}
\begin{gather}
 \begin{aligned}
 \frac{1}{m(\tau)}&\approx\frac{1}{m_0}
 \left(1+\frac{m_0-m(\tau)}{m_0}\right),\quad
 w(\tau)&=\frac{F(\tau)}{T}
 \left(1+\frac{m_0-m(\tau)}{m_0}\right),
 \end{aligned}
 \label{eq:massapprox_thrustweight}\\
 \widetilde{\bm a}_{\mathrm T}=\frac{T}{m_0}w(\tau)
 \begin{bmatrix}
  \cos\bar\theta-\sin\bar\theta\,q_\theta
  -\tfrac12\cos\bar\theta\,q_\theta^2\\
  \sin\bar\theta+\cos\bar\theta\,q_\theta
  -\tfrac12\sin\bar\theta\,q_\theta^2\\
  -\bar\psi-q_\psi
 \end{bmatrix}.
 \label{eq:thrustapprox}
\end{gather}
\end{subequations}
These approximations are suitable for small yaw angles,
moderate pitch increments, and small fractional mass losses.

For the aerodynamic acceleration, mass is frozen at $m_0$
and yaw is neglected in the rotation matrix, yielding
\begin{subequations}\label{eq:aeromodel}
\begin{gather}
 \widetilde{\bm a}_{\mathrm R}=-\frac{\rho S\|\bm v\|}{2m_0}
 \bm B(\theta)\bm v,
 \label{eq:ared}\\
 \bm B(\theta)=\begin{bmatrix}
 C_x\cos^2\theta+C_y\sin^2\theta &
 (C_x-C_y)\sin\theta\cos\theta & 0\\
 (C_x-C_y)\sin\theta\cos\theta &
 C_x\sin^2\theta+C_y\cos^2\theta & 0\\
 0 & 0 & C_z
 \end{bmatrix}.
 \label{eq:B}
\end{gather}
\end{subequations}

The resulting approximate trajectory prediction problem
for given $T$ and $\mu$ is
\begin{equation}
 \begin{aligned}
  (\mathcal P_2)\qquad
  \min_{\ell,\theta(\cdot),\psi(\cdot)}
  \quad &J=\frac12\int_0^{t_{\mathrm f}}
  \left(\dot\theta^2+\dot\psi^2\right)\,\mathrm d\tau\\
  \text{s.t.}\quad
  &\dot{\bm r}=\bm v,\quad \dot{\bm v}=\widetilde{\bm a}_{\mathrm T}+
  \widetilde{\bm a}_{\mathrm R}+\bm g,\quad \text{Eq.~\eqref{eq:schedule}},\\
  &\bm r(0)=\bm r_0,\quad \bm v(0)=\bm v_0,\\
  &r_x(t_{\mathrm f})=r_z(t_{\mathrm f})=0,\quad \bm v(t_{\mathrm f})=\bm 0,\quad \theta(t_{\mathrm f})=\frac{\pi}{2},\quad \psi(t_{\mathrm f})=0,\\
  &\ell>0,\quad m(t_{\mathrm f})>0.
 \end{aligned}
 \label{eq:problem2}
\end{equation}
The unconstrained terminal altitude $r_y(t_{\mathrm f})$ in
$\mathcal P_2$ provides a scalar residual for the guidance
law. Before ignition, it is used to determine the ignition
time. After ignition, the residual is reduced by adjusting
$\mu$ during the high-thrust phase and $T$ during the
low-thrust phase.

Section~3 derives the analytical relations required
to solve $\mathcal P_2$, and Section~4 integrates
these relations into the landing guidance algorithm.

%% file: sections/predictor.tex
\section{Semi-analytical trajectory prediction}
\label{sec:predictor}

To address $\mathcal P_2$, Section~3.1 derives the terminal
equations and reduces the terminal velocity constraint to
a quartic equation for the low-thrust duration $\ell$.
Section~3.2 derives the piecewise cubic attitude structure
and solves for its coefficients. Section~3.3 updates the
aerodynamic residual using the resulting trajectory and
attitude profiles.

For the analytical calculations in this section, the
initial state, $T$, $\mu$, $n$, and other model parameters
are treated as known quantities. Their dependence is
omitted where appropriate.
The remaining time and attitude profiles depend on the
second-order pitch integrals and aerodynamic residual
integrals, which in turn depend on the remaining time
and attitude profiles. This coupling necessitates an
iterative solution. To enable analytical evaluation
at each iteration, the relevant integrals are
evaluated using the preceding estimates and subsequently
updated using the resulting profiles.
The subscript $\mathrm{prev}$ denotes a value from the
preceding iteration or an initial estimate.
The complete iterative procedure, including the correction
of $T$ and $\mu$, is presented in Section~4.

\subsection{Remaining time and reference attitude determination}
\label{sec:terminalprediction}

To facilitate analytical integration, the aerodynamic
acceleration $\widetilde{\bm a}_{\mathrm R}$ in $\mathcal P_2$ is
further approximated by a piecewise polynomial
$\bm a_{\mathrm R}^{\mathrm p}$, whose coefficients are updated in
Section~\ref{sec:aerointerpolation}. Replacing $\widetilde{\bm a}_{\mathrm R}$ with $\bm a_{\mathrm R}^{\mathrm p}$ and
integrating the translational dynamics of $\mathcal P_2$
over $[0,t_{\mathrm f}]$ gives the terminal velocity
$\bm v_{\mathrm f}=\bm v(t_{\mathrm f})$ and position $\bm r_{\mathrm f}=\bm r(t_{\mathrm f})$:
\begin{subequations}\label{eq:terminalintegrals}
\begin{align}
 \bm v_{\mathrm f}&=\bm v_0+\bm g t_{\mathrm f}+
 \int_0^{t_{\mathrm f}}(\widetilde{\bm a}_{\mathrm T}+\bm a_{\mathrm R}^{\mathrm p})\,\mathrm d\tau,
 \label{eq:terminalvelocityintegral}\\
 \bm r_{\mathrm f}&=\bm r_0+\bm v_0t_{\mathrm f}+\tfrac12\bm g t_{\mathrm f}^2+\int_0^{t_{\mathrm f}}(t_{\mathrm f}-\tau)
 (\widetilde{\bm a}_{\mathrm T}+\bm a_{\mathrm R}^{\mathrm p})\,\mathrm d\tau.
 \label{eq:terminalpositionintegral}
\end{align}
\end{subequations}
The factor $(t_{\mathrm f}-\tau)$ in the position integral accounts for the
remaining time over which the velocity change produced at $\tau$
contributes to displacement.

Using the weight $w$ in Eq.~\eqref{eq:massapprox_thrustweight},
define two integral operators:
\begin{equation}
 \begin{aligned}
 \mathcal I_{\ell,\mu}[f]
 &=\int_0^{t_{\mathrm f}}w(\tau;\ell,\mu,T)f(\tau)\,\mathrm d\tau,
 &
 \mathcal R_{\ell,\mu}[f]
 &=\int_0^{t_{\mathrm f}}(t_{\mathrm f}-\tau)w(\tau;\ell,\mu,T)
 f(\tau)\,\mathrm d\tau.
 \end{aligned}
 \label{eq:integrals}
\end{equation}
Let $h=T/(m_0I_{\mathrm{sp}}g_0)$. Combining
Eqs.~\eqref{eq:masshistory} and
\eqref{eq:massapprox_thrustweight} gives
\begin{subequations}\label{eq:closedweightmoments}
\begin{align}
 \mathcal I_{\ell,\mu}[1]
 &=(n\mu+1)\ell+\tfrac h2(n\mu+1)^2\ell^2,
 \label{eq:chi}\\
 \mathcal R_{\ell,\mu}[1]
 &=\tfrac12(n\mu^2+2n\mu+1)\ell^2
 +\tfrac h6(n^2\mu^3+3n^2\mu^2+3n\mu+1)\ell^3.
 \label{eq:positionweightmoment}
\end{align}
\end{subequations}

To eliminate the first-order attitude contributions from
the terminal velocity equation, choose the reference angles
in Eq.~\eqref{eq:angles} as the weighted means
\begin{equation}
 \bar\theta=\frac{\mathcal I_{\ell,\mu}[\theta]}{\mathcal I_{\ell,\mu}[1]},\qquad
 \bar\psi=\frac{\mathcal I_{\ell,\mu}[\psi]}{\mathcal I_{\ell,\mu}[1]}.
 \label{eq:weightedreference}
\end{equation}
Combining Eqs.~\eqref{eq:integrals},
\eqref{eq:weightedreference}, and \eqref{eq:angles} gives
\begin{equation}
 \mathcal I_{\ell,\mu}[q_\theta]=\mathcal I_{\ell,\mu}[q_\psi]=0.
 \label{eq:zeromean}
\end{equation}

The polynomial approximation $\bm a_{\mathrm R}^{\mathrm p}$ consists of
a reference aerodynamic acceleration $\bm a_{\mathrm R}^0$ and a
piecewise cubic residual $\bm e$:
\begin{subequations}\label{eq:aeroprediction}
\begin{gather}
 \bm a_{\mathrm R}^{\mathrm p}(\tau)=\bm a_{\mathrm R}^0(\tau)+\bm e(\tau),\qquad
 \bm a_{\mathrm R}^0(\tau;\ell,\mu)=-\frac{\rho S C_x}{2m_0}
 \|\bm v_0\|\beta(\tau;\ell,\mu)^2\bm v_0,\label{eq:apredict}\\
 \beta(\tau;\ell,\mu)=\begin{cases}
  1-\dfrac{n\tau}{(n\mu+1)\ell},&0\leq\tau<\mu\ell,\\[3pt]
  \dfrac{t_{\mathrm f}-\tau}{(n\mu+1)\ell},&\mu\ell\leq\tau\leq t_{\mathrm f},
 \end{cases}\label{eq:beta}\\
 \sigma(\tau;\ell,\mu)=\begin{cases}
 \tau,&0\leq\tau<\mu\ell,\\
 \tau-\mu\ell,&\mu\ell\leq\tau\leq t_{\mathrm f},
 \end{cases}\label{eq:localtime}\\
 \bm e(\tau)=\bm e_j(\sigma)=\sum_{p=0}^{3}\bm e_{jp}\sigma^p,
 \quad j=1,2.
 \label{eq:residualpolynomial}
\end{gather}
\end{subequations}
Here $j=1,2$ denotes the high- and low-thrust arcs, respectively.
The reference velocity $\beta(\tau;\ell,\mu)\bm v_0$ decreases from
$\bm v_0$ to zero with constant decelerations on each arc in the ratio
$n:1$. It is continuous at the thrust switch. Applying the longitudinal
quadratic drag law to this reference velocity gives $\bm a_{\mathrm R}^0$.
The piecewise cubic residual $\bm e$ approximates the difference between the reduced aerodynamic acceleration $\widetilde{\bm a}_{\mathrm R}$ in Eq.~\eqref{eq:ared} and the reference term $\bm a_{\mathrm R}^0$ along the predicted trajectory.

Substituting Eqs.~\eqref{eq:thrustapprox} and
\eqref{eq:aeroprediction} into
Eq.~\eqref{eq:terminalintegrals} and applying
Eq.~\eqref{eq:zeromean} gives
\begin{subequations}\label{eq:terminalmomentequations}
\begin{align}
 \bm v_{\mathrm f}&=\bm b_{\mathrm v}+\frac{T}{m_0}
 \begin{bmatrix}
  \mathcal I_{\ell,\mu}[1-q_\theta^2/2]\cos\bar\theta\\
  \mathcal I_{\ell,\mu}[1-q_\theta^2/2]\sin\bar\theta\\
  -\mathcal I_{\ell,\mu}[1]\bar\psi
 \end{bmatrix},\label{eq:vf}\\
 \bm r_{\mathrm f}&=\bm b_{\mathrm r}+\frac{T}{m_0}
 \begin{bmatrix}
  \mathcal R_{\ell,\mu}[1-q_\theta^2/2]\cos\bar\theta
  -\mathcal R_{\ell,\mu}[q_\theta]\sin\bar\theta\\
  \mathcal R_{\ell,\mu}[1-q_\theta^2/2]\sin\bar\theta
  +\mathcal R_{\ell,\mu}[q_\theta]\cos\bar\theta\\
  -\mathcal R_{\ell,\mu}[1]\bar\psi-\mathcal R_{\ell,\mu}[q_\psi]
 \end{bmatrix},\label{eq:rf}
\end{align}
\end{subequations}
The zero-mean conditions in Eq.~\eqref{eq:zeromean}
eliminate the first-order attitude contributions from the
terminal velocity equation but not from the terminal position
equation, while the second-order pitch contributions remain
in both equations.
The vectors $\bm b_{\mathrm v}$ and $\bm b_{\mathrm r}$ collect the initial-state,
gravity, and aerodynamic contributions:
\begin{subequations}\label{eq:nonthrustterms}
\begin{align}
 \bm b_{\mathrm v}(\ell,\mu;\bm\xi)&=\bm v_0+\bm g t_{\mathrm f}+\bm\xi-\frac{\rho S C_x}{2m_0}\|\bm v_0\|\Pi(\mu)\ell\bm v_0,
 \label{eq:bv}\\
 \bm b_{\mathrm r}(\ell,\mu;\bar{\bm\xi})&=\bm r_0+\bm v_0t_{\mathrm f}+\tfrac12\bm g t_{\mathrm f}^2+\bar{\bm\xi}-\frac{\rho S C_x}{2m_0}\|\bm v_0\|\bar\Pi(\mu)\ell^2\bm v_0.
 \label{eq:br}
\end{align}
\end{subequations}
For fixed $n$, the dimensionless functions $\Pi(\mu)$
and $\bar\Pi(\mu)$ are defined by the following integrals of
$\beta^2$, where $\beta$ is given in Eq.~\eqref{eq:beta}:
\begin{subequations}\label{eq:baseintegrals}
\begin{align}
 \int_0^{t_{\mathrm f}}\beta(\tau;\ell,\mu)^2\,\mathrm d\tau
 &=\ell\frac{n^2\mu^3+3n\mu^2+3\mu+1}
 {3(n\mu+1)^2}
 =\ell\Pi(\mu),
 \label{eq:Pi}\\
 \int_0^{t_{\mathrm f}}(t_{\mathrm f}-\tau)\beta(\tau;\ell,\mu)^2\,\mathrm d\tau
 &=\ell^2\frac{3+12\mu+6(2n+1)\mu^2
 +4n(n+2)\mu^3+3n^2\mu^4}
 {12(n\mu+1)^2}
 =\ell^2\bar\Pi(\mu).
 \label{eq:Pibar}
\end{align}
\end{subequations}
The aerodynamic residual integrals are defined as
\begin{equation}
 \bm\xi(\ell,\mu;\bm e)
 =\int_0^{t_{\mathrm f}}\bm e\,\mathrm d\tau,\qquad
 \bar{\bm\xi}(\ell,\mu;\bm e)
 =\int_0^{t_{\mathrm f}}(t_{\mathrm f}-\tau)\bm e\,\mathrm d\tau.
 \label{eq:xi}
\end{equation}

\begin{proposition}[Analytical reduction of the terminal velocity constraint]
\label{prop:quartic}
For given $T>0$ and $\mu\geq0$, with the second-order pitch
integral $\mathcal I_{\ell,\mu}[q_\theta^2]$ and the aerodynamic
residual integral $\bm\xi$ held fixed at their preceding
values, imposing $\bm v_{\mathrm f}=\bm0$ in Eq.~\eqref{eq:vf}
yields a scalar quartic equation in the
low-thrust duration $\ell$. For an admissible root, the
reference angles are determined analytically.
\end{proposition}

\begin{proof}
Imposing $\bm v_{\mathrm f}=\bm 0$ in Eq.~\eqref{eq:vf}, squaring
and adding its first two components eliminates $\bar\theta$.
Substitution of Eq.~\eqref{eq:chi} yields
\begin{equation}
 \left\{\frac{T}{m_0}\left[(n\mu+1)\ell
 +\frac h2(n\mu+1)^2\ell^2
 -\frac12\left(\mathcal I_{\ell,\mu}[q_\theta^2]\right)_{\mathrm{prev}}
 \right]\right\}^{\!2}
 =b_{\mathrm{v}x}^2+b_{\mathrm{v}y}^2,
 \label{eq:quartic}
\end{equation}
where the components of $\bm b_{\mathrm v}(\ell,\mu;\bm\xi_{\mathrm{prev}})$
follow from Eq.~\eqref{eq:bv}:
\begin{equation}
 \begin{bmatrix}b_{\mathrm{v}x}\\b_{\mathrm{v}y}\end{bmatrix}
 =\begin{bmatrix}
 v_{x0}+\xi_{x,\mathrm{prev}}\\
 v_{y0}+\xi_{y,\mathrm{prev}}
 \end{bmatrix}
 -\ell\begin{bmatrix}
 \dfrac{\rho S C_x}{2m_0}\|\bm v_0\|\Pi(\mu)v_{x0}\\[4pt]
 g(1+\mu)+\dfrac{\rho S C_x}{2m_0}\|\bm v_0\|\Pi(\mu)v_{y0}
 \end{bmatrix}.
 \label{eq:planarvelocityterms}
\end{equation}
The left-hand side of Eq.~\eqref{eq:quartic} is the square
of a quadratic in $\ell$, whereas the right-hand side is
at most quadratic in $\ell$. Since $h>0$, the fourth-order
coefficient is positive.

Solving Eq.~\eqref{eq:quartic} for $\ell$ yields four roots,
counting multiplicities. The low-thrust duration is selected
from the real roots satisfying
\begin{equation}
 0<\ell<\frac{1}{h(n\mu+1)},\qquad
 \mathcal I_{\ell,\mu}[1]
 -\tfrac12\left(\mathcal I_{\ell,\mu}[q_\theta^2]\right)_{\mathrm{prev}}>0,
 \qquad b_{\mathrm{v}y}<0.
 \label{eq:admissibletime}
\end{equation}
These conditions require positive duration and terminal mass,
a positive in-plane thrust impulse, and an upward reference
thrust direction. If multiple admissible roots exist, the one
closest to the preceding duration in logarithmic distance is
selected, or the smallest admissible root for a cold start.

The remaining time is $t_{\mathrm f}=(1+\mu)\ell$. Substituting the
selected root into Eq.~\eqref{eq:vf} gives
\begin{equation}
 \bar\theta=\operatorname{atan2}(-b_{\mathrm{v}y},-b_{\mathrm{v}x}),\qquad
 \bar\psi=\frac{m_0b_{vz}}{T\mathcal I_{\ell,\mu}[1]}.
 \label{eq:means}
\end{equation}
The resulting $\ell$, $\bar\theta$, and $\bar\psi$ satisfy
Eq.~\eqref{eq:vf} with the prescribed integral values.
\end{proof}

\subsection{Attitude profile optimization}
\label{sec:attitudeprofile}

With $T$, $\mu$, $\ell$, $\bar\theta$, and $\bar\psi$
determined, the remaining task is to construct the attitude
increments $\bm q=(q_\theta,q_\psi)^{\mathsf T}$.
To derive an analytical attitude parameterization for
$\mathcal P_2$, we introduce an auxiliary fixed-time
optimal control problem with affine dynamics.

Freezing the mass at $m_0$ and retaining only the first-order
attitude increments in Eq.~\eqref{eq:thrustapprox}, with
$\bm a_{\mathrm R}^{\mathrm p}(\tau)$ prescribed, gives the affine dynamics
\begin{subequations}\label{eq:affineacceleration}
\begin{gather}
 \dot{\bm v}=\bm a_j^0(\tau)+\bm G_j\bm q,\qquad
 \bm a_j^0(\tau)=\bm g+\bm a_{\mathrm R}^{\mathrm p}(\tau)
 +\frac{F_j}{m_0}
 \begin{bmatrix}
  \cos\bar\theta\\
  \sin\bar\theta\\
  -\bar\psi
 \end{bmatrix},
 \label{eq:affinedrift}\\
 \bm G_j=\frac{F_j}{m_0}
 \begin{bmatrix}
  -\sin\bar\theta&0\\
  \cos\bar\theta&0\\
  0&-1
 \end{bmatrix},
 \qquad \bm G_1=n\bm G_2,
 \label{eq:affinegain}
\end{gather}
\end{subequations}
where $F_1=nT$ and $F_2=T$. 

With $\bm u=\dot{\bm q}$ as the control,
the auxiliary optimal control problem is
\begin{equation}
 \begin{aligned}
  (\mathcal P_3)\qquad
  \min_{\bm u(\cdot)}\quad
  &J=\frac12\int_0^{t_{\mathrm f}}
  \bm u^{\mathsf T}\bm u\,\mathrm d\tau\\
  \text{s.t.}\quad
  &\dot{\bm r}=\bm v,\quad
  \dot{\bm q}=\bm u,\quad \dot{\bm v}=\bm a_j^0(\tau)+\bm G_j\bm q,\\
  &\bm r(0)=\bm r_0,\quad
  \bm v(0)=\bm v_0,\\
  &r_x(t_{\mathrm f})=r_z(t_{\mathrm f})=0,\quad
  \bm v(t_{\mathrm f})=\bm 0,\quad \bm q(t_{\mathrm f})=
  \begin{bmatrix}
   \pi/2-\bar\theta\\
   -\bar\psi
  \end{bmatrix}.
 \end{aligned}
 \label{eq:problem3}
\end{equation}
Here, the initial attitude $\bm q(0)$ and terminal altitude
$r_y(t_{\mathrm f})$ are free, while the switching time $\mu\ell$
and terminal time $t_{\mathrm f}$ are fixed.

\begin{proposition}[Optimal piecewise cubic structure]
\label{prop:cubic}
If $\mathcal P_3$ is feasible, it admits a unique
global minimizer. The optimal attitude increments are
piecewise cubic and continuously differentiable at the
thrust switch.
\end{proposition}

\begin{proof}
Let $L^2([0,t_{\mathrm f}];\mathbb R^2)$ denote the space of
square-integrable control functions, equipped with the norm
$
 \|\bm u\|_{L^2}^2
 =\int_0^{t_{\mathrm f}}\bm u^\mathsf T\bm u\,\mathrm d\tau.
$
Since the terminal attitude is fixed, each control
$\bm u\in L^2([0,t_{\mathrm f}];\mathbb R^2)$ uniquely determines
the attitude history $\bm q$.
The remaining endpoint constraints are continuous affine
functionals of $\bm u$.
Thus, the feasible set is a nonempty closed affine
subset of $L^2([0,t_{\mathrm f}];\mathbb R^2)$.
Since $J=\frac12\|\bm u\|_{L^2}^2$, the Hilbert space
projection theorem guarantees the existence and uniqueness
of the global minimizer.

Since the endpoint constraints are affine in $\bm u$,
normal Lagrange multipliers exist.
The Hamiltonian is
\begin{equation}
 H=\tfrac12\bm u^{\mathsf T}\bm u+\bm\lambda_r^{\mathsf T}\bm v
 +\bm\lambda_v^{\mathsf T}(\bm a_j^0+\bm G_j\bm q)
 +\bm\lambda_q^{\mathsf T}\bm u.
 \label{eq:profilehamiltonian}
\end{equation}
Stationarity and the costate equations give
\begin{equation}\label{eq:profilecostates}
 \bm u=-\bm\lambda_q,\qquad \dot{\bm\lambda}_r=\bm 0,\qquad
 \dot{\bm\lambda}_v=-\bm\lambda_r,\qquad
 \dot{\bm\lambda}_q=-\bm G_j^{\mathsf T}\bm\lambda_v.
\end{equation}
The free initial attitude and terminal altitude in
$\mathcal P_3$ give $\bm\lambda_q(0)=\bm0$ and
$\lambda_{r_y}(t_{\mathrm f})=0$, respectively.
Since the switching and terminal times are fixed, no
free-time transversality condition is required.
In the absence of intermediate constraints and switching
costs, the state and costates are continuous at the switch.
Consequently, both $\bm q$ and $\dot{\bm q}$ are continuous.

From Eq.~\eqref{eq:profilecostates}, $\bm\lambda_r$ is constant,
and the velocity costate is affine in the common shifted time
$s=\tau-t_{\mathrm f}$:
\begin{equation}
 \ddot{\bm q}=\bm G_j^{\mathsf T}\bm\lambda_v,\qquad
 \bm\lambda_v(\tau)=\bm\lambda_v(t_{\mathrm f})-s\bm\lambda_r.
 \label{eq:profilecurvature}
\end{equation}
Integrating twice on each arc yields
\begin{equation}
 \bm q_j(s)=\bm a_j s^3+\bm b_j s^2+\bm c_j s+\bm d_j,\qquad j=1,2.
 \label{eq:cubic}
\end{equation}
Matching the coefficients of $s$ and the constant term in
$\ddot{\bm q}_j=6\bm a_js+2\bm b_j$ and Eq.~\eqref{eq:profilecurvature}
gives
\begin{equation}
 6\bm a_j=-\bm G_j^{\mathsf T}\bm\lambda_r,\qquad
 2\bm b_j=\bm G_j^{\mathsf T}\bm\lambda_v(t_{\mathrm f}).
 \label{eq:cubiccostaterelation}
\end{equation}
Since $\bm G_1=n\bm G_2$, it follows that $\bm a_1=n\bm a_2$
and $\bm b_1=n\bm b_2$. This establishes the structure without solving
for the terminal multipliers.

The unique minimizer of $\mathcal P_3$ therefore has the
stated piecewise cubic structure. For $\mu=0$, the same
argument applies to the single low-thrust arc.
\end{proof}

The optimal profile structure of $\mathcal P_3$ is adopted
as an attitude parameterization for $\mathcal P_2$.
The mass-loss correction and second-order pitch terms
are restored in the coefficient optimization.

In the shifted time coordinate $s=\tau-t_{\mathrm f}$, the switch occurs at
$s=-\ell$. Matching $\bm q_1(-\ell)=\bm q_2(-\ell)$ and
$\dot{\bm q}_1(-\ell)=\dot{\bm q}_2(-\ell)$ in Eq.~\eqref{eq:cubic},
and using the coefficient relations derived in
the proof of Proposition~\ref{prop:cubic},
gives equalities:
\begin{equation}\label{eq:profilejunction}
 (\bm a_1,\bm b_1)=n(\bm a_2,\bm b_2),\quad
 \bm c_1=\bm c_2+(n-1)\ell(2\bm b_2-3\ell\bm a_2),\quad
 \bm d_1=\bm d_2+(n-1)\ell^2(\bm b_2-2\ell\bm a_2).
\end{equation}
These relations allow the four high-thrust coefficient vectors
$(\bm a_1,\bm b_1,\bm c_1,\bm d_1)$ to be eliminated. To incorporate
the relations directly into the profile, introduce two piecewise
basis functions:
\begin{subequations}\label{eq:profilebasis}
\begin{align}
 P_3(s;\ell)&=\begin{cases}
 ns^3-3(n-1)\ell^2s-2(n-1)\ell^3,&s<-\ell,\\
 s^3,&s\geq-\ell,
 \end{cases}\label{eq:P3}\\
 P_2(s;\ell)&=\begin{cases}
 ns^2+2(n-1)\ell s+(n-1)\ell^2,&s<-\ell,\\
 s^2,&s\geq-\ell.
 \end{cases}\label{eq:P2}
\end{align}
\end{subequations}
Using the piecewise basis functions in Eq.~\eqref{eq:profilebasis},
the attitude profile on both arcs can be expressed as
\begin{equation}
 \bm q(s)=\bm a_2P_3(s;\ell)+\bm b_2P_2(s;\ell)+\bm c_2 s+\bm d_2.
 \label{eq:profile}
\end{equation}
By construction, Eq.~\eqref{eq:profile} satisfies all four relations
in Eq.~\eqref{eq:profilejunction} for any low-thrust coefficients.
Since $P_3(0;\ell)=P_2(0;\ell)=0$, the terminal
condition of $\mathcal P_2$ gives:
\begin{equation}
 \bm d_2(\bar\theta,\bar\psi)=\begin{bmatrix}\pi/2-\bar\theta\\-\bar\psi\end{bmatrix}.
 \label{eq:terminalincrement}
\end{equation}
Thus only three coefficient vectors remain.

The terminal attitude and junction conditions have been incorporated
into the polynomial parameterization. The remaining coefficients must
preserve the terminal velocity solution through the zero-mean
conditions in Eq.~\eqref{eq:zeromean} and satisfy the horizontal
position constraints. Setting $r_x(t_{\mathrm f})=r_z(t_{\mathrm f})=0$ in Eq.~\eqref{eq:rf}
gives the required position integrals:
\begin{subequations}\label{eq:horizontalmoments}
\begin{align}
 \mathcal R_{\ell,\mu}[q_\theta]&=\frac{m_0 b_{\mathrm{r}x}}{T\sin\bar\theta}
 +\left(\mathcal R_{\ell,\mu}[1]-\tfrac12\left(\mathcal R_{\ell,\mu}[q_\theta^2]\right)_{\mathrm{prev}}\right)\cot\bar\theta,
 \label{eq:X}\\
 \mathcal R_{\ell,\mu}[q_\psi]&=\frac{m_0 b_{\mathrm{r}z}}{T}-\bar\psi\mathcal R_{\ell,\mu}[1].
 \label{eq:Z}
\end{align}
\end{subequations}
Here $\bm b_{\mathrm r}=\bm b_{\mathrm r}(\ell,\mu;\bar{\bm\xi})$
is given by Eq.~\eqref{eq:br}, with $\bar{\bm\xi}$ evaluated from
the preceding aerodynamic residual polynomials over the current
duration, as described in Section~\ref{sec:guidanceiteration}.
The condition $\sin\bar\theta>0$ follows from
Eqs.~\eqref{eq:admissibletime} and \eqref{eq:means}.
With $\bar{\bm\xi}$ and the preceding second-order pitch position
integral $(\mathcal R_{\ell,\mu}[q_\theta^2])_{\mathrm{prev}}$
held fixed, the right-hand sides of Eq.~\eqref{eq:horizontalmoments}
are known.
Substituting Eq.~\eqref{eq:profile} into
Eqs.~\eqref{eq:zeromean} and \eqref{eq:horizontalmoments}
and using the linearity of the integral operators gives
\begin{equation}\label{eq:channelconstraints}
 \begin{aligned}
 \bm a_2\mathcal I_{\ell,\mu}[P_3]+\bm b_2\mathcal I_{\ell,\mu}[P_2]+\bm c_2\mathcal I_{\ell,\mu}[s]+\bm d_2\mathcal I_{\ell,\mu}[1]&=\bm0,\\
 \bm a_2\mathcal R_{\ell,\mu}[P_3]+\bm b_2\mathcal R_{\ell,\mu}[P_2]+\bm c_2\mathcal R_{\ell,\mu}[s]+\bm d_2\mathcal R_{\ell,\mu}[1]&=\mathcal R_{\ell,\mu}[\bm q],
 \end{aligned}
\end{equation}
where $\mathcal R_{\ell,\mu}[\bm q]$ on the right denotes the prescribed
vector evaluated from Eq.~\eqref{eq:horizontalmoments}. Collecting the
terms in $\bm b_2$ and $\bm c_2$ yields
\begin{equation}
 \underbrace{\begin{bmatrix}
 \mathcal I_{\ell,\mu}[P_2]&\mathcal I_{\ell,\mu}[s]\\
 \mathcal R_{\ell,\mu}[P_2]&\mathcal R_{\ell,\mu}[s]
 \end{bmatrix}}_{\bm M(\ell,\mu)}
 \begin{bmatrix}\bm b_2^{\mathsf T}\\\bm c_2^{\mathsf T}\end{bmatrix}
 = -\begin{bmatrix}
 \mathcal I_{\ell,\mu}[P_3]\\
 \mathcal R_{\ell,\mu}[P_3]
 \end{bmatrix}\bm a_2^{\mathsf T}
 -\begin{bmatrix}
 \mathcal I_{\ell,\mu}[1]\\
 \mathcal R_{\ell,\mu}[1]
 \end{bmatrix}\bm d_2^{\mathsf T}
 +\begin{bmatrix}0\\1\end{bmatrix}
 \mathcal R_{\ell,\mu}[\bm q]^{\mathsf T}.
 \label{eq:linearbc}
\end{equation}
The same $2\times2$ matrix governs both attitude channels. The following result establishes the validity of
this elimination and of the subsequent optimization.

\begin{proposition}[Nondegenerate coefficient reduction and unique optimum]
\label{prop:coefficientreduction}
For $n>1$, $\ell>0$, $\mu\geq0$, and $w(\tau)>0$, the matrix
$\bm M(\ell,\mu)$ in Eq.~\eqref{eq:linearbc} satisfies
$\det\bm M>0$. For fixed terminal increments and prescribed position
integrals, each choice of $\bm a_2\in\mathbb R^2$ therefore determines
unique $\bm b_2$ and $\bm c_2$. The angle-rate objective restricted to
this family is a strictly convex quadratic in $\bm a_2$ and has a
unique global minimizer.
\end{proposition}

\begin{proof}
Set $x=-s=t_{\mathrm f}-\tau$ and define $p(x)=P_2(-x;\ell)/x$ for $x>0$.
Equation~\eqref{eq:P2} gives
\begin{equation}
 p(x)=\begin{cases}
 x,&0<x\leq\ell,\\
 nx-2(n-1)\ell+(n-1)\ell^2/x,&x>\ell,
 \end{cases}
\end{equation}
The function is continuous at $x=\ell$, and its derivative is $1$
for $0<x\leq\ell$ and $n-(n-1)\ell^2/x^2>0$ for $x>\ell$.
Hence $p$ is strictly increasing. From the definition
of $\bm M$ and the integral operators in Eq.~\eqref{eq:integrals},
\begin{equation}
 \begin{aligned}
 \det\bm M={}&\left(\int_0^{t_{\mathrm f}}wx\,\mathrm d\tau\right)
 \left(\int_0^{t_{\mathrm f}}wx^2p(x)\,\mathrm d\tau\right)
 -\left(\int_0^{t_{\mathrm f}}wxp(x)\,\mathrm d\tau\right)
 \left(\int_0^{t_{\mathrm f}}wx^2\,\mathrm d\tau\right)\\
 ={}&\left(\int_0^{t_{\mathrm f}}wx\,\mathrm d\tau\right)^2
 \operatorname{Cov}_{\nu}(x,p(x))>0,
 \end{aligned}
 \label{eq:detproof}
\end{equation}
where $\nu$ is the probability measure on $[0,t_{\mathrm f}]$ with density
$xw(t_{\mathrm f}-x;\ell,\mu,T)/\int_0^{t_{\mathrm f}}wx\,\mathrm d\tau$. Indeed,
\begin{equation*}
 \operatorname{Cov}_{\nu}(x,p(x))=\tfrac12\int_0^{t_{\mathrm f}}\int_0^{t_{\mathrm f}}(x-y)(p(x)-p(y))\,\mathrm d\nu(x)\mathrm d\nu(y)>0,
\end{equation*}
since $p$ is strictly increasing and the measure has positive weight
on an interval of nonzero length.

Solving Eq.~\eqref{eq:linearbc} and substituting the coefficients
into Eq.~\eqref{eq:profile} leaves only the free coefficient vector
$\bm a_2$:
\begin{subequations}\label{eq:scalarprofile}
\begin{gather}
 \begin{aligned}
 U(s;\ell,\mu)&=P_3(s;\ell)-\begin{bmatrix}P_2(s;\ell)&s\end{bmatrix}
 \bm M^{-1}\begin{bmatrix}\mathcal I_{\ell,\mu}[P_3]\\\mathcal R_{\ell,\mu}[P_3]\end{bmatrix},\\
 \bm V(s)&=\bm d_2+\begin{bmatrix}
 -\mathcal I_{\ell,\mu}[1]\bm d_2&\mathcal R_{\ell,\mu}[\bm q]-\mathcal R_{\ell,\mu}[1]\bm d_2
 \end{bmatrix}\bm M^{-\mathsf T}\begin{bmatrix}P_2(s;\ell)\\s\end{bmatrix},
 \end{aligned}
 \label{eq:UV}\\
 \bm q(s)=\bm a_2 U(s;\ell,\mu)+\bm V(s).
 \label{eq:reducedprofile}
\end{gather}
\end{subequations}
The vector function $\bm V$ depends on $\ell$, $\mu$, $\bm d_2$,
and the prescribed position integrals in Eq.~\eqref{eq:horizontalmoments}.
Substituting Eq.~\eqref{eq:reducedprofile} into the
angle-rate objective gives
\begin{equation}
 \begin{aligned}
 J(\bm a_2)&=\tfrac12\int_0^{t_{\mathrm f}}\|\bm a_2\dot U+\dot{\bm V}\|^2\,\mathrm d\tau\\
 &=\frac{\|\bm a_2\|^2}{2}\int_0^{t_{\mathrm f}}\dot U^2\,\mathrm d\tau
 +\bm a_2^{\mathsf T}\int_0^{t_{\mathrm f}}\dot U\dot{\bm V}\,\mathrm d\tau
 +\frac12\int_0^{t_{\mathrm f}}\|\dot{\bm V}\|^2\,\mathrm d\tau.
 \end{aligned}
 \label{eq:channelobjective}
\end{equation}
On the low-thrust arc, $U$ has a unit cubic coefficient and therefore
cannot be constant. It follows that
\begin{equation}
 \nabla_{\bm a_2}^2J=\left(\int_0^{t_{\mathrm f}}\dot U^2\,\mathrm d\tau\right)\bm I_2\succ0.
\end{equation}
Setting $\nabla_{\bm a_2}J=\bm0$ gives the unique minimizer
\begin{equation}
\bm a_2^*=-\left(\int_0^{t_{\mathrm f}}\dot U^2\,\mathrm d\tau\right)^{-1}
 \int_0^{t_{\mathrm f}}\dot U\dot{\bm V}\,\mathrm d\tau.
 \label{eq:amin}
\end{equation}
\end{proof}

Equation~\eqref{eq:amin} gives the unique minimizer
within the adopted piecewise cubic profile family.
Since all the required integrands are piecewise
polynomials in $s$, their integrals can be evaluated
analytically using the expressions in \ref{app:integrals}.
The resulting attitude profile is used to update
the second-order pitch integrals
$\mathcal I_{\ell,\mu}[q_\theta^2]$ and
$\mathcal R_{\ell,\mu}[q_\theta^2]$.

\subsection{Aerodynamic residual approximation}
\label{sec:aerointerpolation}

With the remaining time and attitude profiles obtained in
Sections~3.1 and~3.2, the piecewise cubic residual $\bm e$
in Eq.~\eqref{eq:residualpolynomial} is constructed by Hermite
interpolation of the difference between the reduced
and reference aerodynamic accelerations.
At the interpolation nodes, the residual and its
first derivative satisfy
\begin{equation}
 \bm e(\tau)=\widetilde{\bm a}_{\mathrm R}(\tau)-\bm a_{\mathrm R}^0(\tau),\quad
 \dot{\bm e}(\tau)=\dot{\widetilde{\bm a}}_{\mathrm R}(\tau)
 -\dot{\bm a}_{\mathrm R}^0(\tau),
 \quad \tau\in\{0,\mu\ell,t_{\mathrm f}\},
 \label{eq:residualconditions}
\end{equation}
where the derivative conditions at the thrust switch
are imposed separately on the two adjoining arcs
using the corresponding one-sided derivatives.
The initial velocity is known and the terminal velocity
is prescribed by $\mathcal P_2$. Taking the thrust-switch time
$\mu\ell$ as the upper limit in Eq.~\eqref{eq:terminalvelocityintegral} gives
\begin{equation}
 \bm v(\mu\ell)=\bm v_0+\bm g\mu\ell+
 \int_0^{\mu\ell}(\widetilde{\bm a}_{\mathrm T}+\bm a_{\mathrm R}^{\mathrm p})\,\mathrm d\tau.
 \label{eq:switchvelocity}
\end{equation}
Here $\bm a_{\mathrm R}^{\mathrm p}$ is evaluated using the residual
polynomial from the preceding iteration. The pitch and
pitch rate at the arc endpoints follow from
Eq.~\eqref{eq:profile}.

Differentiating Eq.~\eqref{eq:ared} along the predicted trajectory,
for $\|\bm v\|>0$, gives
\begin{equation}
 \dot{\widetilde{\bm a}}_{\mathrm R}=-\frac{\rho S}{2m_0}\left[
 \frac{\bm v^{\mathsf T}\dot{\bm v}}{\|\bm v\|}\bm B\bm v
 +\|\bm v\|\left(\bm B\dot{\bm v}+\frac{\mathrm d\bm B}{\mathrm d\theta}\bm v\dot\theta\right)\right],
 \label{eq:adot}
\end{equation}
where $\bm B(\theta)$ is given by Eq.~\eqref{eq:B} and
$\dot{\bm v}=\widetilde{\bm a}_{\mathrm T}+\bm a_{\mathrm R}^{\mathrm p}+\bm g$ is evaluated
with the existing residual estimate. From Eqs.~\eqref{eq:apredict}
and \eqref{eq:beta},
\begin{equation}
 \dot{\bm a}_{\mathrm R}^0=-\frac{\rho S C_x}{m_0}\|\bm v_0\|\beta\dot\beta\,\bm v_0,\qquad
 \dot\beta=-\frac{1}{(n\mu+1)\ell}\begin{cases}n,&\tau<\mu\ell,\\1,&\tau>\mu\ell.\end{cases}
 \label{eq:baseaeroderivative}
\end{equation}
At the thrust switch, velocity and attitude are continuous:
\begin{equation}
 \bm v(\mu\ell^-)=\bm v(\mu\ell^+),\quad
 \theta(\mu\ell^-)=\theta(\mu\ell^+),\quad
 \dot\theta(\mu\ell^-)=\dot\theta(\mu\ell^+).
 \label{eq:switchcontinuity}
\end{equation}
Consequently, Eq.~\eqref{eq:residualconditions} gives
\begin{equation}
 \bm e_1(\mu\ell)=\bm e_2(0).
 \label{eq:residualcontinuity}
\end{equation}
Since both $\dot{\bm v}$ and $\dot\beta$ may be discontinuous
at the switch, $\dot{\bm e}_1(\mu\ell)$ and $\dot{\bm e}_2(0)$
are evaluated separately.

At $t_{\mathrm f}$, both $\bm v$ and $\beta$ vanish. The reduced and reference
aerodynamic accelerations are quadratic in velocity magnitude and
have zero time derivatives there for bounded acceleration and angle
rate. Consequently, the terminal conditions can be set directly to
\begin{equation}
 \bm e_2(\ell)=\bm0,\qquad \dot{\bm e}_2(\ell)=\bm0.
 \label{eq:terminalresidual}
\end{equation}

For the high-thrust arc, the four coefficients of $\bm e_1(\sigma)$
in Eq.~\eqref{eq:residualpolynomial} are determined by
$\bm e_1(0)$, $\bm e_1(\mu\ell)$, $\dot{\bm e}_1(0)$, and
$\dot{\bm e}_1(\mu\ell)$ using cubic Hermite interpolation. Similarly,
$\bm e_2(0)$, $\bm e_2(\ell)$, $\dot{\bm e}_2(0)$, and
$\dot{\bm e}_2(\ell)$ determine the low-thrust residual. The endpoint
data are obtained from Eqs.~\eqref{eq:residualconditions}--\eqref{eq:terminalresidual},
with the appropriate one-sided derivative at the switch. If $\mu=0$,
only the low-thrust residual is constructed. The aerodynamic residual integrals
$\bm\xi$ and $\bar{\bm\xi}$ in Eq.~\eqref{eq:xi} are then evaluated
analytically from the updated polynomials using the expressions in \ref{app:integrals}.

Together with the second-order pitch integrals,
the updated aerodynamic residuals complete the
analytical calculations required for trajectory
prediction. These quantities are coupled with the
remaining time and attitude profiles, and are updated
iteratively in the guidance algorithm developed
in Section~4.

%% file: sections/guidance.tex
\section{Landing guidance law and implementation}

\begin{figure}[!htbp]
 \centering
 \includegraphics[width=0.85\linewidth]{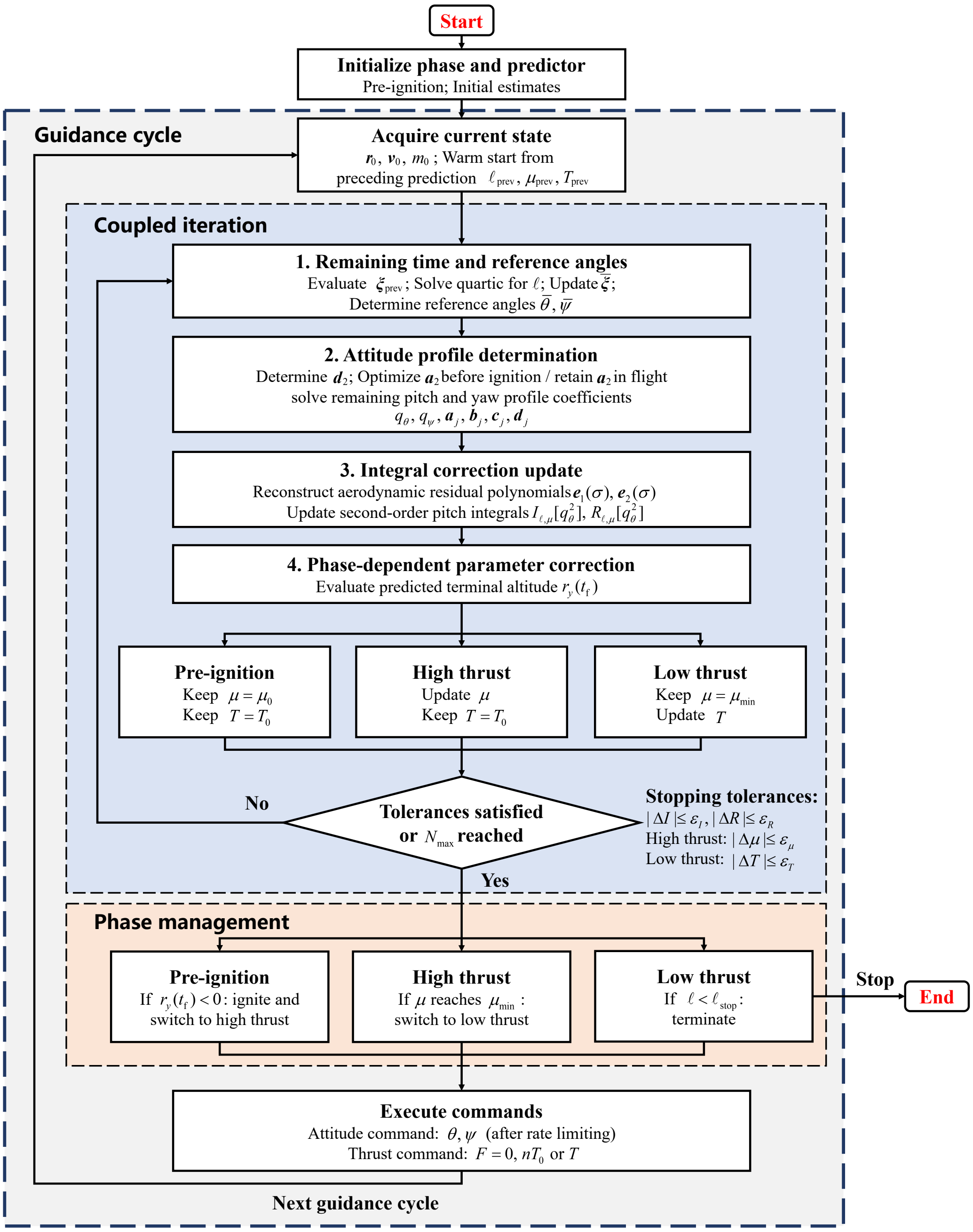}
 \caption{Overall framework of the proposed landing guidance method.}
 \label{fig:framework}
\end{figure}

Based on the analytical relations derived in Section~3,
a landing guidance algorithm is developed for powered
descent with two-level thrust switching.
Section~4.1 establishes the phase-dependent strategy
for correcting the terminal altitude.
Section~4.2 integrates the analytical calculations
and phase-parameter updates into a unified
iterative procedure.
Section~4.3 describes the closed-loop guidance
implementation.
The overall guidance framework is illustrated in
Fig.~\ref{fig:framework}.

\subsection{Phase-dependent guidance law}
\label{sec:phaseguidance}

In $\mathcal P_2$, the terminal altitude is left
unconstrained for given $T$ and $\mu$.
The predicted terminal altitude $r_y(t_{\mathrm f})$, evaluated
from Eq.~\eqref{eq:rf}, therefore provides a scalar
residual for determining the ignition time, thrust
switching time, and low-thrust level.
A positive value indicates that the vehicle is predicted to
reach zero velocity above the target plane, whereas a negative
value indicates that the predicted braking trajectory extends
below it. A zero value corresponds to the desired terminal
altitude. This quantity is used to determine the ignition time,
the duration of the high-thrust phase, and the low-thrust
level, as follows.

\begin{enumerate}
 \item \textbf{Pre-ignition phase.}
 Let $T_0$ denote the nominal low-thrust level and $\mu_0$
 the initial duration ratio. The predictor uses $T=T_0$
 and $\mu=\mu_0$, while the vehicle continues unpowered
 descent. As the vehicle approaches the target plane,
 ignition is triggered at the first guidance cycle for
 which $r_y(t_{\mathrm f})<0$, and the high thrust $nT_0$ is commanded.

 \item \textbf{High-thrust phase.}
 With the actual thrust maintained at $nT_0$, the duration
 ratio $\mu$ is adjusted to drive the predicted terminal
 altitude toward zero. This changes the allocation of the
 remaining powered flight between the two thrust levels.
 When the updated $\mu$ reaches a prescribed lower bound
$\mu_{\min}$ close to zero, the remaining high-thrust
duration is considered negligible, and the thrust is
switched to the low-thrust level in the current guidance
cycle.

 \item \textbf{Low-thrust phase.}
With the high-thrust phase completed, the thrust magnitude
$T$ becomes the adjustable parameter for correcting the
predicted terminal altitude. The predictor retains
$\mu=\mu_{\min}$, and the commanded thrust magnitude is
given by $T$.
\end{enumerate}

A small positive $\mu_{\min}>$ is introduced to avoid
degeneration of the high-thrust arc in the trajectory
predictor, allowing the same two-arc analytical formulation
to be used throughout the powered descent. During the
low-thrust phase, the remaining high-thrust arc exists
only in the prediction model and has a negligible duration.

\subsection{Coupled iterative solution}
\label{sec:guidanceiteration}

During powered flight, the active phase parameter is updated
using the predicted terminal altitude. During the high-thrust
phase, holding $\ell$ and the reference attitude fixed and
neglecting aerodynamic and mass-loss effects gives the
approximate sensitivity
\begin{equation}
 D_\mu=v_{y0}\ell+
 \left(\frac{nT_0}{m_0}\sin\bar\theta-g\right)
 (1+\mu)\ell^2.
 \label{eq:guidanceDmu}
\end{equation}
At iteration $k$, denote the predicted terminal-altitude
residual by
\begin{equation}
 H^{(k)}\equiv r_y^{(k)}(t_{\mathrm f}).
 \label{eq:guidanceH}
\end{equation}
When two successive parameter--residual pairs are
available, the secant slope is calculated as
\begin{equation}
 S_\mu^{(k)}=
 \frac{H^{(k)}-H^{(k-1)}}
 {\mu^{(k)}-\mu^{(k-1)}}.
 \label{eq:guidancesecantslope}
\end{equation}
The duration-ratio correction is determined by the
following safeguarded secant rule:
\begin{subequations}\label{eq:guidancemuupdate}
\begin{align}
\mathcal A_\mu^{(k)}
&=
\left(
|\mu^{(k)}-\mu^{(k-1)}|
>\varepsilon_{\mu,\mathrm{sep}}
\right)
\land
\left(
\gamma_{\min}<
\frac{S_\mu^{(k)}}{D_\mu^{(k)}}<
\gamma_{\max}
\right)
\land
\left(
\left|\frac{H^{(k)}}{S_\mu^{(k)}}\right|
\leq\Delta\mu_{\max}
\right),
\label{eq:muadmissibility}\\
\delta\mu^{(k)}
&=
\begin{cases}
-\dfrac{H^{(k)}}{S_\mu^{(k)}},
&\mathcal A_\mu^{(k)}\text{ is satisfied},\\[4pt]
-\beta_\mu\dfrac{H^{(k)}}{D_\mu^{(k)}},
&\text{otherwise},
\end{cases}
\label{eq:guidancemuincrement}\\
\mu^{(k+1)}
&=
\max\left\{
\mu_{\min},\,\mu^{(k)}+\delta\mu^{(k)}
\right\}.
\label{eq:guidancemustate}
\end{align}
\end{subequations}
Here $D_\mu^{(k)}$ is evaluated from
Eq.~\eqref{eq:guidanceDmu} at iteration $k$.
The parameter $\varepsilon_{\mu,\mathrm{sep}}$ specifies
the minimum separation between successive duration
ratios, while $\gamma_{\min}$ and $\gamma_{\max}$ define
the admissible range of the secant-to-approximate-slope
ratio, with
$0<\gamma_{\min}<\gamma_{\max}$.
The parameter $\Delta\mu_{\max}$ limits the magnitude
of the secant correction, and $\beta_\mu$ is the damping
factor used in the sensitivity-based correction.
The lower bound $\mu_{\min}$ prevents degeneration of
the high-thrust arc.

The three safeguards are evaluated sequentially in the
order shown. The secant correction is used only when
all three conditions are satisfied. If no preceding
parameter--residual pair is available, or if any
safeguard is violated, the damped sensitivity-based
correction in the second branch is applied instead.
The numerical values of these parameters are listed in
Table~\ref{tab:simulation_parameters}.
The pair $(\mu^{(k)},H^{(k)})$ is retained for the
subsequent high-thrust iteration.

During the low-thrust phase, setting $r_y(t_{\mathrm f})=0$ in
Eq.~\eqref{eq:rf} with the other prediction quantities held
fixed gives the thrust update at iteration $k$:
\begin{equation}
 T^{(k+1)}=-\frac{m_0b_{ry}}
 {\mathcal R_{\ell,\mu}[1-q_\theta^2/2]\sin\bar\theta
 +\mathcal R_{\ell,\mu}[q_\theta]\cos\bar\theta}.
 \label{eq:guidanceTupdate}
\end{equation}

The remaining flight time, attitude profiles, aerodynamic
residuals, second-order pitch integrals, and phase parameters
are mutually dependent. Rather than solving $\mathcal P_2$
to convergence for each update of $T$ or $\mu$, these
quantities are updated successively within a single
iteration loop. The analytical relations derived in
Section~3 are combined with the phase-parameter updates
to form the complete iterative procedure. During the
high-thrust phase, the secant slope reuses the terminal-altitude
residuals from two successive iterations, and therefore does
not require an additional trajectory prediction. At each
guidance cycle, the preceding prediction provides initial
estimates for the calculation.
Each iteration consists of the following steps:
\begin{enumerate}
 \item \textbf{Remaining time and reference angles.}
 Evaluate $\bm\xi$ using the preceding aerodynamic residual
 polynomials and remaining duration. With this integral and the preceding second-order pitch
velocity integral, solve Eq.~\eqref{eq:quartic} using the
quartic formula and select an admissible root $\ell$. Evaluate $\bar{\bm\xi}$ from the
 same residual polynomials over the updated duration and
 determine the reference angles using Eq.~\eqref{eq:means}.

 \item \textbf{Attitude profile determination.}
 Determine $\bm d_2$ from Eq.~\eqref{eq:terminalincrement}.
 Obtain $\bm a_2$ from Eq.~\eqref{eq:amin} before ignition or
 retain its prescribed value during powered flight, as
 described in Section~4.3. With the preceding second-order
 pitch position integral, determine the remaining coefficients
 from Eq.~\eqref{eq:linearbc}.

\item \textbf{Aerodynamic residual and pitch integral update.}
Reconstruct the aerodynamic residual polynomials according
to Section~3.3 for use in the next iteration.
Evaluate the second-order pitch integrals
$\mathcal I_{\ell,\mu}[q_\theta^2]$ and
$\mathcal R_{\ell,\mu}[q_\theta^2]$ from the updated
attitude profiles.

 \item \textbf{Phase-parameter update.}
 Evaluate $r_y(t_{\mathrm f})$ using Eq.~\eqref{eq:rf} with the updated
 second-order pitch position integral and the position integral of the
 aerodynamic residual obtained in Step~1. Keep $T$ and $\mu$ fixed before ignition,
 update $\mu$ using Eq.~\eqref{eq:guidancemuupdate} during
 high thrust, or update $T$ using Eq.~\eqref{eq:guidanceTupdate}
 during low thrust.
\end{enumerate}
The updated aerodynamic residual polynomials, pitch integrals,
remaining duration, and phase parameters are carried into the
next iteration.

The stopping conditions are
\begin{equation}
 |\Delta\mathcal I_{\ell,\mu}[q_\theta^2]|\leq\varepsilon_{\mathcal I},\quad
 |\Delta\mathcal R_{\ell,\mu}[q_\theta^2]|\leq\varepsilon_{\mathcal R},
 \label{eq:pitchconvergence}
\end{equation}
with an additional condition during powered flight:
\begin{equation}
 \begin{cases}
  |\Delta\mu|\leq\varepsilon_\mu,&\text{high-thrust phase},\\
  |\Delta T|\leq\varepsilon_T,&\text{low-thrust phase}.
 \end{cases}
 \label{eq:phaseconvergence}
\end{equation}
Here $\Delta$ denotes the change between successive iterations,
and the $\varepsilon$ terms are the prescribed tolerances.
The iteration stops when the applicable conditions are met or
the prescribed iteration limit $N_{\max}$ is reached. The local convergence properties of the coupled
iteration are analyzed in \ref{app:convergence},
and the resulting sufficient conditions are examined
numerically in Section~\ref{sec:convergence}.

\subsection{Closed-loop guidance implementation}
\label{sec:closedloop}

The guidance law is implemented in a receding-horizon manner
with a guidance period $\Delta t_{\mathrm g}$. At each guidance cycle,
the measured position, velocity, and mass define the initial
state for trajectory prediction, and the preceding prediction
provides initial estimates for the iterative procedure
in Section~4.2.

Before ignition, the cubic coefficient vector $\bm a_2$ is
optimized at each iteration using Eq.~\eqref{eq:amin}.
Since minimizing the angle-rate objective over each
prediction horizon does not necessarily ensure smoothness
of the resulting closed-loop commands, $\bm a_2$ is fixed
at its value obtained at ignition to retain the cubic
component of the planned attitude profiles during powered
flight. The remaining coefficients, reference angles, and flight
duration are updated at each subsequent guidance cycle.
For prescribed $\bm a_2$, the remaining coefficients are
determined by Eqs.~\eqref{eq:terminalincrement}
and \eqref{eq:linearbc}.

Attitude guidance during unpowered descent is beyond the
scope of this study. During powered flight, the desired
attitude angles are obtained from the initial point of
the predicted profiles, i.e., $\tau=0$ or $s=-t_{\mathrm f}$:
\begin{equation}
 \begin{bmatrix}
  \theta_{\mathrm d}\\
  \psi_{\mathrm d}
 \end{bmatrix}
 =
 \begin{bmatrix}
  \bar\theta\\
  \bar\psi
 \end{bmatrix}
 +\bm q(-t_{\mathrm f}).
 \label{eq:attitudecommand}
\end{equation}
The thrust command follows the phase-dependent law in
Section~4.1:
\begin{equation}
 F_{\mathrm c}=\begin{cases}
  0,&\text{pre-ignition phase},\\
  nT_0,&\text{high-thrust phase},\\
  T,&\text{low-thrust phase}.
 \end{cases}
 \label{eq:thrustcommand}
\end{equation}

At the command execution stage, the commanded pitch and
yaw angles track their desired values subject to independent
rate limits:
\begin{equation}
 |\dot\theta_{\mathrm c}|\leq\omega_{\max},
 \qquad
 |\dot\psi_{\mathrm c}|\leq\omega_{\max},
 \label{eq:attituderatelimit}
\end{equation}
where $\omega_{\max}$ denotes the prescribed angular rate
limit. Rate limiting is applied after guidance command generation.

The thrust command is held constant over each guidance
interval, and the guidance procedure is repeated upon
receiving the updated vehicle state at the next guidance
cycle.
Guidance terminates during the low-thrust phase when
the remaining duration $\ell$ falls below a prescribed
small positive threshold $\ell_{\mathrm{stop}}$.

%% file: sections/results.tex
\section{Simulation results}
\label{sec:results}

Section~5.1 compares the proposed guidance method with numerical
optimization methods in a representative landing scenario.
Section~5.2 evaluates the closed-loop performance and local convergence
properties under initial-state dispersion.
The initial-state vector is denoted by
$\bm x_0=(r_{x0},r_{y0},r_{z0},v_{x0},v_{y0},v_{z0},m_0)^{\mathsf T}$.
The simulation parameters are summarized in Table~\ref{tab:simulation_parameters}.

\suppressfloats[t]
\begin{table}[!htbp]
\centering
\caption{Initial conditions and simulation parameters.}
\label{tab:simulation_parameters}
\footnotesize
\setlength{\tabcolsep}{5pt}
\renewcommand{\arraystretch}{1.12}
\begin{tabular*}{\linewidth}{@{\extracolsep{\fill}}lrlrlr@{}}
\toprule
Parameter & Value & Parameter & Value & Parameter & Value\\
\midrule
$r_{x0}$ & $420\,\mathrm{m}$
  & $r_{y0}$ & $3585\,\mathrm{m}$
  & $r_{z0}$ & $-105\,\mathrm{m}$\\
$v_{x0}$ & $-45\,\mathrm{m/s}$
  & $v_{y0}$ & $-265\,\mathrm{m/s}$
  & $v_{z0}$ & $20\,\mathrm{m/s}$\\
$m_0$ & $73645\,\mathrm{kg}$
  & $T_0$ & $0.700\,\mathrm{MN}$
  & $nT_0$ & $2.100\,\mathrm{MN}$\\
$n$ & $3$
  & $g$ & $9.800\,\mathrm{m/s^2}$
  & $\rho$ & $1.225\,\mathrm{kg/m^3}$\\
$I_{\mathrm{sp}}$ & $310\,\mathrm{s}$
  & $S$ & $10\,\mathrm{m^2}$
  & $C_x$ & $1$\\
$C_y=C_z$ & $7$
  & $\mu_0$ & $0.500$
  & $\mu_{\min}$ & $1.00\times10^{-6}$\\
$\beta_\mu$ & $0.500$
  & $\varepsilon_{\mu,\mathrm{sep}}$ & $1.00\times10^{-9}$
  & $\gamma_{\min}$ & $0.100$\\
$\gamma_{\max}$ & $5$
  & $\Delta\mu_{\max}$ & $0.100$
  & $\Delta t_{\mathrm g}$ & $10\,\mathrm{ms}$\\
$N_{\max}$ & $50$
  & $\omega_{\max}$ & $5^\circ/\mathrm{s}$
  & $\varepsilon_{\mathcal I}$ & $1.00\times10^{-6}\,\mathrm{s}$\\
$\varepsilon_{\mathcal R}$ & $1.00\times10^{-6}\,\mathrm{s^2}$
  & $\varepsilon_\mu$ & $1.00\times10^{-6}$
  & $\varepsilon_T$ & $2\,\mathrm{N}$\\
$\ell_{\mathrm{stop}}$ & $0.100\,\mathrm{s}$ & & & &\\
\bottomrule
\end{tabular*}
\end{table}

\subsection{Comparison with optimization-based methods}
\label{subsec:comparison}

The proposed closed-loop guidance method is compared with three
open-loop trajectory optimization solutions: a fuel-minimizing
solution obtained by nonlinear programming (NLP), and two
attitude-smoothness solutions obtained by NLP and successive
convex programming (SCP).
Both NLP and SCP are well-established methods for trajectory
optimization, and their implementation details are therefore
omitted here.
The NLP problems are formulated using CasADi~\cite{casadi} and solved by IPOPT~\cite{wachter2006},
while the convex subproblems in SCP are solved by ECOS~\cite{domahidi2013ecos}.
The dynamics are discretized using the fourth-order Runge--Kutta
method, with 7, 19, and 26 nodes in the pre-ignition, high-thrust,
and low-thrust phases, respectively, yielding 50 distinct nodes
with shared phase boundaries.
All three optimization methods use the initial state given in
Table~\ref{tab:simulation_parameters} and impose the terminal constraints
$\bm r(t_{\mathrm f})=\bm 0$ and $\bm v(t_{\mathrm f})=\bm 0$.
Unlike these open-loop solutions, the proposed method continuously
updates the guidance commands according to the current vehicle
state throughout powered descent.

The NLP and SCP formulations impose $0.4\leq\mu\leq0.6$ on the
duration ratio of the two powered phases, whereas the proposed
guidance updates the remaining-duration ratio online from $\mu_0$.
The fuel-minimizing NLP allows the total thrust to vary within
$[0.5nT_0,nT_0]$ and $[0.5T_0,T_0]$ during the high- and low-thrust
phases, respectively.
Both attitude-smoothness optimizations prescribe the thrust levels
as $nT_0$ and $T_0$.
The proposed method maintains the high thrust at $nT_0$ and updates
the low-thrust magnitude online from $T_0$.
For all four methods, the pitch and yaw rates are limited to
$\omega_{\max}$ during powered flight.

\begin{figure}[tbp]
\centering
\includegraphics[width=\linewidth,height=0.64\textheight,keepaspectratio]{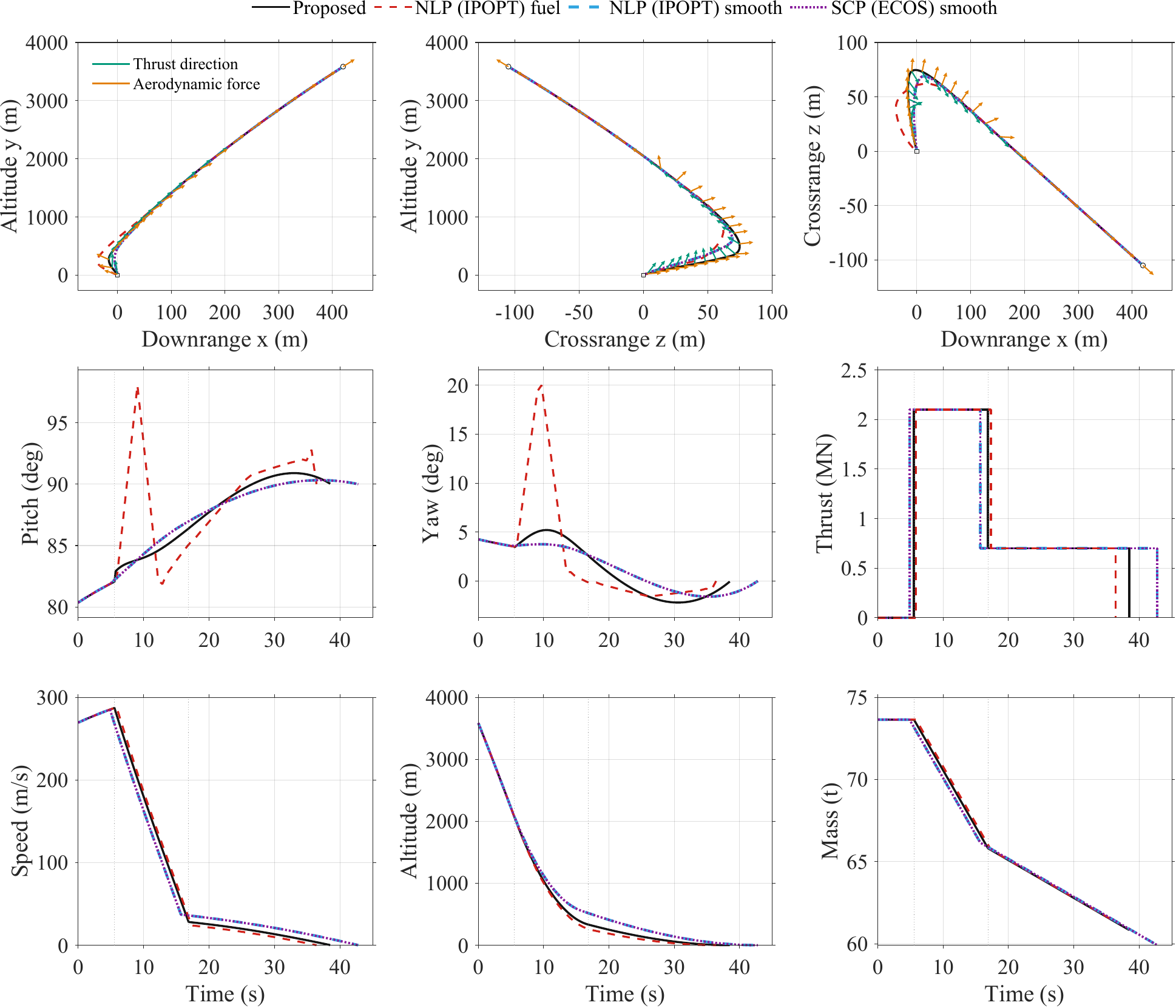}
\caption{Comparison of the proposed closed-loop guidance and the
three open-loop solutions.}
\label{fig:typical_comparison}
\end{figure}

Table~\ref{tab:typical_comparison} summarizes the fuel consumption,
attitude smoothness, and computation time of the four methods,
where attitude smoothness is quantified by the angle-rate cost
$J$ defined in Eq.~\eqref{eq:problem1}.
The computation time is measured using single-core C implementations
on two hardware platforms: a desktop computer equipped with an
Intel Core Ultra 9 285K processor (3.7~GHz performance-core base
frequency) and a Huawei Atlas 200I DK A2 embedded board
(1.0~GHz CPU frequency).
For the numerical optimization methods, the computation time is
averaged over ten complete trajectory optimization runs.
For the proposed method, the computation time per guidance call
is averaged over ten complete closed-loop simulations.

\begin{table}[tbp]
\centering
\caption{Flight performance and mean computation time in the typical
scenario. Computation times are measured per guidance call for the
proposed method and per complete plan for the numerical methods.}
\label{tab:typical_comparison}
\small
\setlength{\tabcolsep}{3pt}
\renewcommand{\arraystretch}{1.15}
\begin{tabular*}{\linewidth}{@{\extracolsep{\fill}}llrrrr@{}}
\toprule
Method & Objective
& \multicolumn{1}{c}{Fuel}
& \multicolumn{1}{c}{Angle-rate cost}
& \multicolumn{1}{c}{Desktop}
& \multicolumn{1}{c@{}}{Embedded}\\
& 
& \multicolumn{1}{c}{(kg)}
& \multicolumn{1}{c}{($\mathrm{rad^2/s}$)}
& \multicolumn{1}{c}{time (ms)}
& \multicolumn{1}{c@{}}{time (ms)}\\
\midrule
Proposed    & --     & 12810.917 & 0.00189  & 0.00324 & 0.0281\\
NLP (IPOPT) & Fuel   & 12315.059 & 0.0540   & 138.689 & 1715.737\\
NLP (IPOPT) & Smooth & 13733.850 & 0.000727 & 238.626  & 3190.571\\
SCP (ECOS)  & Smooth & 13733.850 & 0.000727 & 42.680  & 447.105\\
\bottomrule
\end{tabular*}
\end{table}

Figure~\ref{fig:typical_comparison} compares the trajectories, attitude
profiles, thrust histories, and state histories of the four methods.
Although the fuel-minimizing NLP achieves the lowest propellant
consumption, its pitch and yaw angles exhibit pronounced
fluctuations during powered descent.
Such rapid attitude variations increase the demands on the
attitude control system and are undesirable for safe and stable
landing in practical applications.
In contrast, the proposed method generates substantially smoother
attitude profiles, comparable to those obtained by the two
attitude-smoothness optimizations.

As shown in Table~\ref{tab:typical_comparison}, the proposed method
consumes only $4.026\%$ more propellant than the fuel-minimizing
NLP, while reducing the attitude-rate cost by $96.502\%$.
Compared with the two attitude-smoothness optimizations, the
proposed method reduces propellant consumption by $6.720\%$,
while maintaining a sufficiently smooth attitude evolution.
These results demonstrate that the proposed method achieves a
favorable compromise between fuel economy and attitude smoothness.

More importantly, the proposed method exhibits a substantial
advantage in computational efficiency.
Compared with SCP, its mean computation time is reduced by
$99.992\%$ on the desktop computer and $99.994\%$ on the
embedded board.
On the embedded board, the proposed method requires only
$0.0281$~ms per guidance call, whereas SCP requires 
$447$~ms to generate a complete trajectory.
The latter is considerably longer than the prescribed guidance
period of $10$~ms, making repeated SCP-based trajectory
optimization impractical at the required guidance frequency.
The proposed method, in contrast, provides a substantial
computational margin for high-frequency closed-loop guidance.

\subsection{Monte Carlo study}
\label{subsec:montecarlo}
\label{sec:convergence}

\begin{figure}[tbp]
\centering
\includegraphics[width=\linewidth,height=0.64\textheight,keepaspectratio]{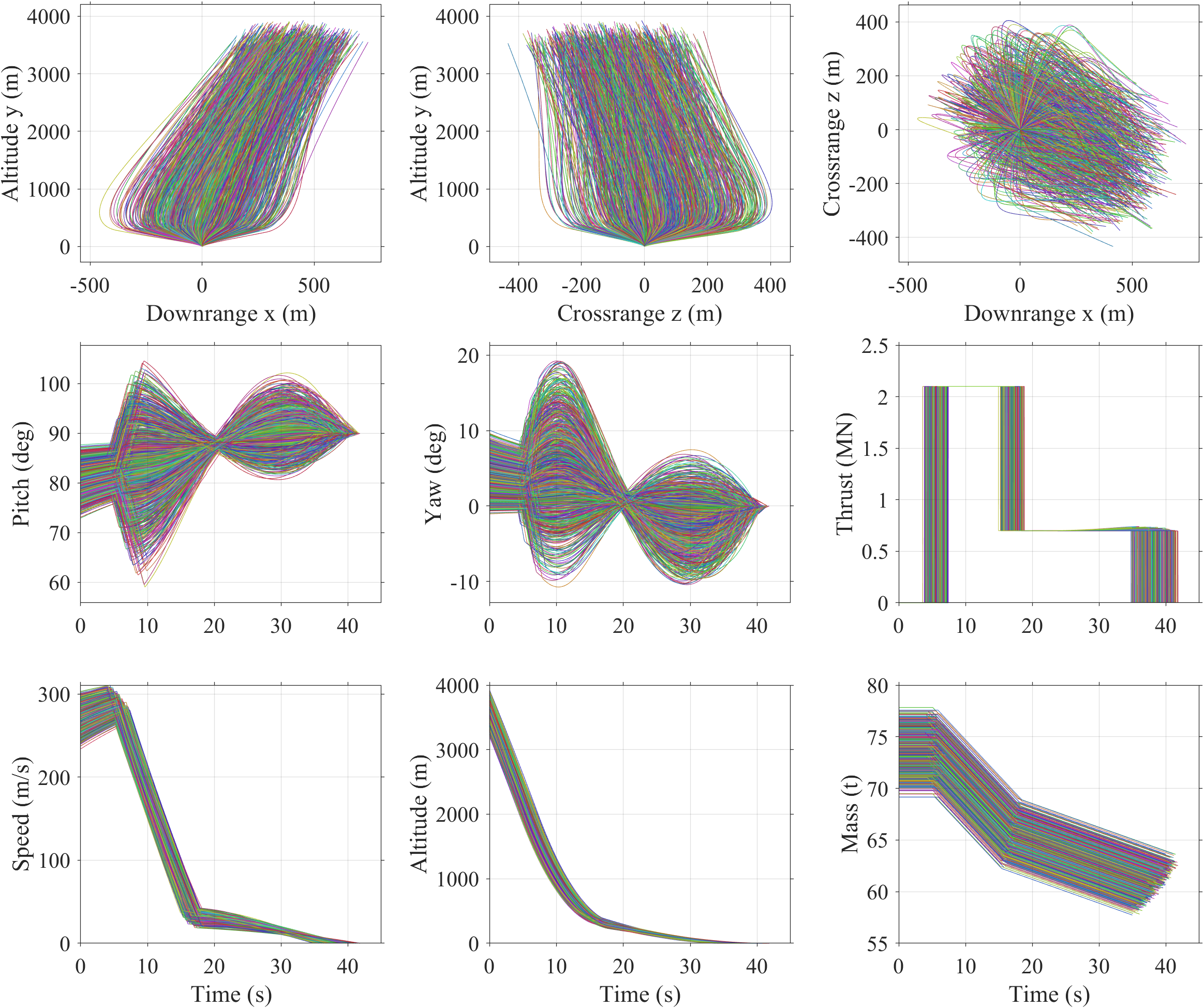}
\caption{Closed-loop Monte Carlo trajectories and histories under
initial-state dispersion.}
\label{fig:monte_carlo}
\end{figure}

A total of 1024 initial states are sampled uniformly by volume
within a seven-dimensional ellipsoid centered at the nominal
initial state given in Table~\ref{tab:simulation_parameters}.
The semi-axis lengths corresponding to the components of
$\bm x_0$ are
$[350~\mathrm{m},\allowbreak 425~\mathrm{m},\allowbreak 350~\mathrm{m},\allowbreak 
40~\mathrm{m/s},\allowbreak 40~\mathrm{m/s},\allowbreak 30~\mathrm{m/s},\allowbreak  
5125~\mathrm{kg}]$.

Figure~\ref{fig:monte_carlo} illustrates the closed-loop trajectories,
attitude profiles, thrust histories, and state histories.
All 1024 cases achieve successful landing despite the considerable
dispersion in the initial conditions. Table~\ref{tab:monte_carlo} summarizes the mean and 95th percentile
(P95) of the performance metrics over all 1024 trajectories.
The iteration counts and computation times are recorded for every
guidance call using the C implementation on the desktop computer.
The mean touchdown speed is $0.430$~m/s, and the P95 horizontal
touchdown error is only $25.516~\mu\mathrm{m}$.
The mean and P95 numbers of iterations per guidance call are
7.243 and 18, respectively, with corresponding computation times
of 0.00424~ms and 0.0107~ms.
These results demonstrate the landing accuracy and computational
efficiency of the proposed method under initial-state dispersion.

\begin{table}[tbp]
\centering
\caption{Monte Carlo performance statistics.}
\label{tab:monte_carlo}
\small
\setlength{\tabcolsep}{12pt}
\renewcommand{\arraystretch}{1.16}
\begin{tabular}{@{}lrr@{}}
\toprule
Metric & Mean & P95\\
\midrule
Iterations per guidance call & 7.243 & 18\\
Guidance computation time (ms) & 0.00424 & 0.0107\\
Touchdown speed (m/s) & 0.430 & 0.491\\
Horizontal touchdown error ($\mu\mathrm{m}$) & 12.412 & 25.516\\
\bottomrule
\end{tabular}
\end{table}

To further investigate the convergence properties of the proposed
method, the Jacobian matrices of the coupled iteration are
evaluated numerically at converged fixed points using the
finite-difference method described in \ref{app:convergence}.
For each of the 1024 trajectories, three evaluation points are
selected at 20\%, 50\%, and 80\% of the duration of each flight
phase.
The resulting spectral-radius ranges are
\begin{equation}
\begin{aligned}
    \rho(\bm J_{\mathrm{pre}})\in[0.372,0.594],\quad
    \rho(\bm J_{\mathrm H})\in[0.752,0.941],\quad
    \rho(\bm J_{\mathrm L})\in[0.00368,0.301].
\end{aligned}
\label{eq:spectral_radius_results}
\end{equation}
The spectral radii are strictly less than unity at all evaluated
fixed points, satisfying the sufficient condition for local
asymptotic convergence established in \ref{app:convergence}.
These numerical results demonstrate the local convergence of the
coupled iteration at the evaluated fixed points across the
sampled initial-state domain.

%% file: sections/conclusion.tex
\section{Conclusions}

A semi-analytical powered-landing guidance method has been developed
for reusable launch vehicles with two-level thrust switching and
attitude smoothness requirements.
By exploiting the terminal velocity and position integrals,
the trajectory prediction problem is reduced to a scalar quartic
equation and a low-dimensional quadratic optimization.
A piecewise cubic approximation of the aerodynamic residual retains
analytical integrability, while a phase-dependent guidance law integrates
ignition determination, thrust-switching adjustment, and low-thrust
regulation into a unified closed-loop framework.

Numerical results show that the proposed method reduces the
attitude-rate cost by 96.502\% relative to the fuel-minimizing NLP
solution, with only 4.026\% additional propellant consumption.
All 1024 Monte Carlo cases achieve successful landing, with
a mean iteration count of 7.243 and a 95th percentile of 18 per
guidance call.
On the embedded platform, the proposed method requires an average
of 0.0281~ms per guidance call, representing a 99.994\% reduction
in computation time compared with a complete SCP trajectory
optimization.
Furthermore, the spectral radii of the coupled iteration
Jacobians are below unity at all evaluated fixed points,
numerically supporting local convergence.
These results demonstrate the potential of the proposed method
for high-frequency onboard powered-landing guidance.

%% file: sections/appendix.tex
\numberwithin{equation}{section}
\renewcommand{\theequation}{\Alph{section}.\arabic{equation}}

\section{Analytical evaluation of the integral operators}
\label{app:integrals}

In the shifted time coordinate $s=\tau-t_{\mathrm f}$, the two arcs
occupy the intervals $[-t_{\mathrm f},-\ell]$ and $[-\ell,0]$.
From Eqs.~\eqref{eq:masshistory} and
\eqref{eq:massapprox_thrustweight}, the weight on arc $j$
can be written as $w_j(s)=\gamma_j(A_j+B_js)$, where
\begin{equation}
 \begin{aligned}
 (\gamma_1,A_1,B_1)&=(n,1+nh t_{\mathrm f},nh),\\
 (\gamma_2,A_2,B_2)&=(1,1+h(n\mu+1)\ell,h).
 \end{aligned}
 \label{eq:appweights}
\end{equation}
Let $s_j^-$ and $s_j^+$ denote the endpoints of arc $j$.
For any nonnegative integer $k$, the weighted monomial moments are
\begin{equation}
 M_{jk}=\int_{s_j^-}^{s_j^+}w_j(s)s^k\,\mathrm ds=\gamma_j\left[
 \frac{A_js^{k+1}}{k+1}+\frac{B_js^{k+2}}{k+2}
 \right]_{s_j^-}^{s_j^+}.
 \label{eq:M}
\end{equation}
For a piecewise polynomial with
$f_j(s)=\sum_{k=0}^{K}p_{jk}s^k$ on arc $j$, the integral
operators in Eq.~\eqref{eq:integrals} become
\begin{equation}
 \mathcal I_{\ell,\mu}[f]
 =\sum_{j=1}^{2}\sum_{k=0}^{K}p_{jk}M_{jk},\quad
 \mathcal R_{\ell,\mu}[f]
 =-\sum_{j=1}^{2}\sum_{k=0}^{K}p_{jk}M_{j,k+1}.
 \label{eq:linearM}
\end{equation}
In particular, for the cubic pitch increment
$q_{\theta,j}(s)=\sum_{k=0}^{3}p_{jk}s^k$, the second-order
pitch integrals are
\begin{equation}
 \mathcal I_{\ell,\mu}[q_\theta^2]
 =\sum_{j=1}^{2}\sum_{k,l=0}^{3}p_{jk}p_{jl}M_{j,k+l},\quad
 \mathcal R_{\ell,\mu}[q_\theta^2]
 =-\sum_{j=1}^{2}\sum_{k,l=0}^{3}p_{jk}p_{jl}M_{j,k+l+1}.
 \label{eq:quadraticM}
\end{equation}
Thus, moments through order seven suffice for the weighted
integrals of the cubic attitude profiles and their squares.
The unweighted integrals in Eq.~\eqref{eq:amin} are evaluated
in the same manner by setting $w_j=1$.

For the aerodynamic residual in
Eq.~\eqref{eq:residualpolynomial}, let
$L_1=\mu\ell$, $L_2=\ell$ be the arc durations and
$\tau_1=0$, $\tau_2=\mu\ell$ their start times.
Integrating the local-time polynomials gives the aerodynamic residual
integrals in Eq.~\eqref{eq:xi}:
\begin{subequations}\label{eq:appresidualintegrals}
\begin{align}
 \bm\xi&=\sum_{j=1}^{2}\sum_{k=0}^{3}
 \frac{\bm e_{jk}L_j^{k+1}}{k+1},
 \label{eq:xiM}\\
 \bar{\bm\xi}&=\sum_{j=1}^{2}\sum_{k=0}^{3}\bm e_{jk}
 \left(\frac{(t_{\mathrm f}-\tau_j)L_j^{k+1}}{k+1}
 -\frac{L_j^{k+2}}{k+2}\right).
 \label{eq:xibarM}
\end{align}
\end{subequations}

\section{Local convergence of the coupled iteration}
\label{app:convergence}

For a given initial state and active flight phase, let
$\bm z^{(k)}$ collect the predictor quantities carried
between successive iterations, including the remaining
low-thrust duration, the two second-order pitch integrals,
and the coefficients of the piecewise cubic aerodynamic
residual:
\begin{equation}
\bm z^{(k)}
=
\left[
\ell^{(k)},
\left(\mathcal I_{\ell,\mu}[q_\theta^2]\right)^{(k)},
\left(\mathcal R_{\ell,\mu}[q_\theta^2]\right)^{(k)},
(\bm e_{10}^{(k)})^{\mathsf T},
(\bm e_{11}^{(k)})^{\mathsf T},
\ldots,
(\bm e_{23}^{(k)})^{\mathsf T}
\right]^{\mathsf T}.
\label{eq:appiterationstate}
\end{equation}
Here, $\bm e_{jk}$ denotes the coefficient vectors
of the piecewise cubic residual in
Eq.~\eqref{eq:residualpolynomial}, with
$j=1,2$ and $k=0,\ldots,3$.

The iteration state depends on the active flight phase.
Before ignition, both phase parameters are fixed, and
the state is
$\bm y_{\mathrm{pre}}^{(k)}=\bm z^{(k)}$.
During the high-thrust phase, the duration ratio is
adjustable, giving
\begin{equation}
\bm y_{\mathrm H}^{(k)}
=
\left[
(\bm z^{(k)})^{\mathsf T},
\mu^{(k)}
\right]^{\mathsf T}.
\label{eq:apphighstate}
\end{equation}
During the low-thrust phase, the thrust magnitude is
adjustable, giving
\begin{equation}
\bm y_{\mathrm L}^{(k)}
=
\left[
(\bm z^{(k)})^{\mathsf T},
T^{(k)}
\right]^{\mathsf T}.
\label{eq:applowstate}
\end{equation}

For each active phase, one complete iteration in
Section~\ref{sec:guidanceiteration} defines a mapping
\begin{equation}
\bm y_{\phi}^{(k+1)}
=
\mathcal F_{\phi}(\bm y_{\phi}^{(k)}),
\qquad
\phi\in\{\mathrm{pre},\mathrm H,\mathrm L\},
\label{eq:appiterationmap}
\end{equation}
where $\mathcal F_{\phi}$ incorporates the analytical
trajectory prediction, attitude-profile determination,
aerodynamic residual and pitch integral updates, and the applicable
phase-parameter update.

Let $\bm y_{\phi}^{*}$ denote a fixed point of the
corresponding iteration map. The Jacobian evaluated
at this fixed point is
\begin{equation}
\bm J_{\phi}
=
\left.
\frac{\partial\mathcal F_{\phi}}
{\partial\bm y_{\phi}}
\right|_{\bm y_{\phi}=\bm y_{\phi}^{*}}.
\label{eq:appjacobian}
\end{equation}
For a continuously differentiable iteration map,
the local error dynamics are
\begin{equation}
\delta\bm y_{\phi}^{(k+1)}
=
\bm J_{\phi}\delta\bm y_{\phi}^{(k)}
+
o\left(
\|\delta\bm y_{\phi}^{(k)}\|
\right),
\label{eq:appjacobianlinearization}
\end{equation}
where
$\delta\bm y_{\phi}^{(k)}
=\bm y_{\phi}^{(k)}-\bm y_{\phi}^{*}$.
A sufficient condition for local asymptotic convergence
is therefore
\begin{equation}
\rho(\bm J_{\phi})<1,
\label{eq:appjacobiancondition}
\end{equation}
where $\rho(\cdot)$ denotes the spectral radius.

Although the high-thrust phase employs a safeguarded
secant correction, the local convergence analysis can
still be conducted using the Jacobian of the complete
iteration map. At an interior fixed point, two
successive duration ratios coincide. Since the
parameter-separation threshold
$\varepsilon_{\mu,\mathrm{sep}}$ is positive, the
secant correction is not activated in a sufficiently
small neighborhood of the fixed point. Instead, the
damped sensitivity-based correction is applied.
Therefore, the local iteration can be represented by
a one-step mapping, and its convergence is governed
by the spectral radius of the corresponding Jacobian.

For numerical evaluation, the Jacobian is calculated
by finite differences of the complete one-iteration
mapping around its converged fixed point. 

%% file: references.bib
@article{acikmese2007,
 author={A{\c{c}}{\i}kme{\c{s}}e, Beh{\c{c}}et and Ploen, Scott R.},
 title={Convex programming approach to powered descent guidance for {Mars} landing},
 journal={Journal of Guidance, Control, and Dynamics},year={2007},volume={30},number={5},pages={1353--1366},doi={10.2514/1.27553}}

@article{blackmore2010,
 author={Blackmore, Lars and A{\c{c}}{\i}kme{\c{s}}e, Beh{\c{c}}et and Scharf, Daniel P.},
 title={Minimum-landing-error powered-descent guidance for {Mars} landing using convex optimization},
 journal={Journal of Guidance, Control, and Dynamics},year={2010},volume={33},number={4},pages={1161--1171},doi={10.2514/1.47202}}

@article{malyuta2021,
 author={Malyuta, Danylo and Yu, Yue and Elango, Purnanand and A{\c{c}}{\i}kme{\c{s}}e, Beh{\c{c}}et},
 title={Advances in trajectory optimization for space vehicle control},
 journal={Annual Reviews in Control},year={2021},volume={52},pages={282--315},doi={10.1016/j.arcontrol.2021.04.013}}

@article{malyutaTutorial,
 author={Malyuta, Danylo and Reynolds, Taylor P. and Szmuk, Michael and Lew, Thomas and Bonalli, Riccardo and Pavone, Marco and A{\c{c}}{\i}kme{\c{s}}e, Beh{\c{c}}et},
 title={Convex optimization for trajectory generation: A tutorial on generating dynamically feasible trajectories reliably and efficiently},
 journal={IEEE Control Systems},year={2022},volume={42},number={5},pages={40--113},doi={10.1109/MCS.2022.3187542}}

@article{lu2019,
 author={Lu, Ping},title={Augmented {Apollo} powered descent guidance},
 journal={Journal of Guidance, Control, and Dynamics},year={2019},volume={42},number={3},pages={447--457},doi={10.2514/1.G004048}}

@article{lu2018,
 author={Lu, Ping},title={Propellant-optimal powered descent guidance},
 journal={Journal of Guidance, Control, and Dynamics},year={2018},volume={41},number={4},pages={813--826},doi={10.2514/1.G003243}}

@article{szmuk2020,
 author={Szmuk, Michael and Reynolds, Taylor P. and A{\c{c}}{\i}kme{\c{s}}e, Beh{\c{c}}et},
 title={Successive convexification for real-time six-degree-of-freedom powered descent guidance with state-triggered constraints},
 journal={Journal of Guidance, Control, and Dynamics},year={2020},volume={43},number={8},pages={1399--1413},doi={10.2514/1.G004549}}

@article{songWang2021,
 author={Song, Zhengyu and Wang, Cong},title={Powered soft landing guidance method for launchers with non-cluster configured engines},
 journal={Acta Astronautica},year={2021},volume={189},pages={379--390},doi={10.1016/j.actaastro.2021.09.003}}

@article{casadi,
 author={Andersson, Joel A. E. and Gillis, Joris and Horn, Greg and Rawlings, James B. and Diehl, Moritz},
 title={{CasADi}: A software framework for nonlinear optimization and optimal control},
 journal={Mathematical Programming Computation},year={2019},volume={11},pages={1--36},doi={10.1007/s12532-018-0139-4}}

@article{culler1957,
 author={Culler, G. J. and Fried, B. D.},title={Universal gravity turn trajectories},
 journal={Journal of Applied Physics},year={1957},volume={28},number={6},pages={672--676},doi={10.1063/1.1722828}}

@article{cheng1966,
 author={Cheng, R. K. and Conrad, D. A. and Meredith, C. M.},title={Design considerations for {Surveyor} guidance},
 journal={Journal of Spacecraft and Rockets},year={1966},volume={3},number={11},pages={1569--1576},doi={10.2514/3.28709}}

@article{wei2019,
 author={Wei, Changzhu and Ju, Xiaozhe and Xu, Dafu and Wu, Rong and Cui, Naigang},
 title={Guidance and control for return process of vertical takeoff vertical landing reusable launching vehicle},
 journal={Acta Aeronautica et Astronautica Sinica},year={2019},volume={40},number={7},pages={322782},
 doi={10.7527/S1000-6893.2019.22782},note={In Chinese}}

@inproceedings{najson2005,
 author={Najson, F. and Mease, K. D.},title={A computationally non-expensive guidance algorithm for fuel efficient soft landing},
 booktitle={AIAA Guidance, Navigation, and Control Conference and Exhibit},year={2005},note={AIAA Paper 2005-6289},doi={10.2514/6.2005-6289}}

@inproceedings{rea2010,
 author={Rea, J. R. and Bishop, R. H.},title={Analytical dimensional reduction of a fuel optimal powered descent subproblem},
 booktitle={AIAA Guidance, Navigation, and Control Conference},year={2010},note={AIAA Paper 2010-8026},doi={10.2514/6.2010-8026}}

@article{acikmese2013,
 author={A{\c{c}}{\i}kme{\c{s}}e, Beh{\c{c}}et and Carson, III, John M. and Blackmore, Lars},
 title={Lossless convexification of nonconvex control bound and pointing constraints of the soft landing optimal control problem},
 journal={IEEE Transactions on Control Systems Technology},year={2013},volume={21},number={6},pages={2104--2113},doi={10.1109/TCST.2012.2237346}}

@article{harris2014,
 author={Harris, M. W. and A{\c{c}}{\i}kme{\c{s}}e, Beh{\c{c}}et},
 title={Lossless convexification of non-convex optimal control problems for state constrained linear systems},
 journal={Automatica},year={2014},volume={50},number={9},pages={2304--2311},doi={10.1016/j.automatica.2014.06.008}}

@article{blackmore2012,
 author={Blackmore, Lars and A{\c{c}}{\i}kme{\c{s}}e, Beh{\c{c}}et and Carson, III, John M.},
 title={Lossless convexification of control constraints for a class of nonlinear optimal control problems},
 journal={Systems \& Control Letters},year={2012},volume={61},number={8},pages={863--870},doi={10.1016/j.sysconle.2012.04.010}}

@article{malyuta2020,
 author={Malyuta, Danylo and A{\c{c}}{\i}kme{\c{s}}e, Beh{\c{c}}et},
 title={Lossless convexification of optimal control problems with semi-continuous inputs},
 journal={IFAC-PapersOnLine},year={2020},volume={53},number={2},pages={6843--6850},doi={10.1016/j.ifacol.2020.12.341}}

@inproceedings{mao2016,
 author={Mao, Yuanqi and Szmuk, Michael and A{\c{c}}{\i}kme{\c{s}}e, Beh{\c{c}}et},
 title={Successive convexification of non-convex optimal control problems and its convergence properties},
 booktitle={2016 IEEE 55th Conference on Decision and Control},year={2016},pages={3636--3641},doi={10.1109/CDC.2016.7798816}}

@article{mao2017,
 author={Mao, Yuanqi and Dueri, Daniel and Szmuk, Michael and A{\c{c}}{\i}kme{\c{s}}e, Beh{\c{c}}et},
 title={Successive convexification of non-convex optimal control problems with state constraints},
 journal={IFAC-PapersOnLine},year={2017},volume={50},number={1},pages={4063--4069},doi={10.1016/j.ifacol.2017.08.789}}

@inproceedings{szmuk2016,
 author={Szmuk, Michael and A{\c{c}}{\i}kme{\c{s}}e, Beh{\c{c}}et and Berning, Jr., Andrew W. and Huntington, Geoffrey},
 title={Successive convexification for fuel-optimal powered landing with aerodynamic drag and non-convex constraints},
 booktitle={AIAA Guidance, Navigation, and Control Conference},year={2016},note={AIAA Paper 2016-0378},doi={10.2514/6.2016-0378}}

@inproceedings{bonalli2019,
 author={Bonalli, Riccardo and Cauligi, Abhishek and Bylard, Andrew and Pavone, Marco},
 title={{GuSTO}: Guaranteed sequential trajectory optimization via sequential convex programming},
 booktitle={2019 International Conference on Robotics and Automation},year={2019},pages={6741--6747},doi={10.1109/ICRA.2019.8794205}}

@article{liGong2025,
 author={Li, Wen-Bo and Gong, Sheng-Ping},
 title={Convex formulation and efficiency enhancement for powered landing guidance with second-order cone probability constraints},
 journal={IEEE Transactions on Aerospace and Electronic Systems},year={2025},volume={61},number={2},pages={1742--1763},doi={10.1109/TAES.2024.3458940}}

@article{ono2015,
 author={Ono, Masahiro and Pavone, Marco and Kuwata, Yoshiaki and Balaram, J.},
 title={Chance-constrained dynamic programming with application to risk-aware robotic space exploration},
 journal={Autonomous Robots},year={2015},volume={39},number={4},pages={555--571},doi={10.1007/s10514-015-9467-7}}

@article{chai2021,
 author={Chai, R. and Tsourdos, A. and Savvaris, A. and Wang, S. and Xia, Y. and Chai, S.},
 title={Fast generation of chance-constrained flight trajectory for unmanned vehicles},
 journal={IEEE Transactions on Aerospace and Electronic Systems},year={2021},volume={57},number={2},pages={1028--1045},doi={10.1109/TAES.2020.3037417}}

@article{wachter2006,
 author={W{\"a}chter, Andreas and Biegler, Lorenz T.},
 title={On the implementation of an interior-point filter line-search algorithm for large-scale nonlinear programming},
 journal={Mathematical Programming},year={2006},volume={106},pages={25--57},
 doi={10.1007/s10107-004-0559-y}}

@inproceedings{topcu2005,
 author={Topcu, Ufuk and Casoliva, Jordi and Mease, Kenneth D.},
 title={Fuel efficient powered descent guidance for {Mars} landing},
 booktitle={AIAA Guidance, Navigation, and Control Conference and Exhibit},
 year={2005},
 pages={4484--4494},
 doi={10.2514/6.2005-6286}}

@inproceedings{carson2011,
 author={Carson, III, John M. and A{\c{c}}{\i}kme{\c{s}}e, Beh{\c{c}}et and Blackmore, Lars},
 title={Lossless convexification of powered-descent guidance with non-convex thrust bound and pointing constraints},
 booktitle={Proceedings of the 2011 American Control Conference},
 year={2011},
 pages={2651--2656},
 doi={10.1109/ACC.2011.5990959}}

@inproceedings{harris2013linear,
 author={Harris, M. W. and A{\c{c}}{\i}kme{\c{s}}e, Beh{\c{c}}et},
 title={Lossless convexification for a class of optimal control problems with linear state constraints},
 booktitle={2013 IEEE 52nd Annual Conference on Decision and Control},
 year={2013},
 pages={7113--7118},
 doi={10.1109/CDC.2013.6761017}}

@inproceedings{harris2013quadratic,
 author={Harris, M. W. and A{\c{c}}{\i}kme{\c{s}}e, Beh{\c{c}}et},
 title={Lossless convexification for a class of optimal control problems with quadratic state constraints},
 booktitle={2013 American Control Conference},
 year={2013},
 pages={3415--3420},
 doi={10.1109/ACC.2013.6580359}}

@article{yazar2020,
 author={Yazar, O. and Keskin, M. F. and Gezici, S.},
 title={Power-efficient positioning for visible light systems via chance constrained optimization},
 journal={IEEE Transactions on Aerospace and Electronic Systems},
 year={2020},
 volume={56},
 number={5},
 pages={4124--4131},
 doi={10.1109/TAES.2020.2982304}}

@inproceedings{domahidi2013ecos,
 author={Domahidi, Alexander and Chu, Eric and Boyd, Stephen},
 title={{ECOS}: An {SOCP} solver for embedded systems},
 booktitle={2013 European Control Conference (ECC)},year={2013},pages={3071--3076},
 doi={10.23919/ECC.2013.6669541}}
